\documentclass[a4paper,11pt,reqno]{amsart}
\usepackage[centertags]{amsmath}
\usepackage{amsfonts,amssymb,amsthm,dsfont,cases,amscd,esint,enumerate, stmaryrd}
\usepackage[T1]{fontenc}
\usepackage[english]{babel}
\usepackage[applemac]{inputenc}
\usepackage{newlfont}
\usepackage{color}
\usepackage[width=17cm, top=1in, bottom=1.5in,centering]{geometry} 
\usepackage{fancyhdr}
\usepackage{comment}

\theoremstyle{plain}
\newtheorem{theor}{Theorem}[section]
\newtheorem{lem}[theor]{Lemma}
\newtheorem{prop}[theor]{Proposition}
\newtheorem{cor}[theor]{Corollary}
\newtheorem{defin}[theor]{Definition}
\newtheorem{rem}[theor]{Remark}

\mathchardef\emptyset="001F
\numberwithin{equation}{section}

\newcommand{\R}{\mathbb R}
\newcommand{\Z}{\mathbb Z}
\newcommand{\T}{\mathbb T}

\newcommand{\Dd}{{\mathbb D}}
\newcommand{\Law}{{\operatorname{Law}}}
\newcommand{\TV}{{\operatorname{TV}}}
\newcommand{\e}{\varepsilon}
\newcommand{\Dc}{\mathcal{D}}

\newcommand{\Vl}{{\operatorname{Vl}}}
\newcommand{\Det}{\operatorname{det}}
\newcommand{\op}{\operatorname{op}}
\newcommand{\Ccal}{\mathcal{C}}

\newcommand{\Uc}{\mathcal{U}}
\newcommand{\Pc}{\mathcal{P}}

\newcommand{\Mcal}{\mathcal{M}}

\newcommand{\Id}{\operatorname{Id}}
\newcommand{\E}{\mathbb{E}}
\newcommand{\Var}{\operatorname{Var}}

\newcommand{\Sym}{{\operatorname{sym}}}


\usepackage[colorlinks,citecolor=black,urlcolor=black]{hyperref}

\title{Approximate Liouville flow method for mean field}
\date{December 23, 2026}

\author[M.~Duerinckx]{Mitia Duerinckx}
\address[M.~Duerinckx]{Universit\'e Libre de Bruxelles, D\'epartement de Ma\-th\'e\-matiques, 1050 Brussels, Belgium}
\email{mitia.duerinckx@ulb.be}
\author[P.-E.~Jabin]{Pierre-Emmanuel Jabin}
\address[P.-E.~Jabin]{Penn State University, Department of Mathematics, State College, PA 16802, USA}
\email{pejabin@psu.edu}

\begin{document}

\begin{abstract}
We develop a new method for mean-field limits of classical interacting particle systems, based on the construction of an approximate flow for the Liouville equation. More precisely, this method proves the convergence of the likelihood ratio of the $N$-particle distribution with respect to the mean-field product law. This constitutes a new type of result that goes substantially beyond the mean-field limit: in particular, it characterizes fluctuations around mean-field, as well as microscopic statistics.
The limiting likelihood ratio is characterized as the solution of an infinite-dimensional kinetic equation in a space of Gaussian functionals --- the ``Gaussian Liouville equation''. Our construction of approximate finite-particle flows is based on the explicit Wick series for the latter.

This approach allows us to treat fairly singular interactions. For deterministic Newton dynamics, we cover Coulomb interactions in 2D and a wide range of sub-Coulomb interactions in 3D, both repulsive and attractive. In the presence of velocity diffusion, we further cover Coulomb interactions in 3D.
\end{abstract}

\maketitle
\setcounter{tocdepth}{1}
\tableofcontents
\allowdisplaybreaks

\subsection*{Note on this first version}
{\it The present manuscript is still in a preliminary state, which we plan to expand and improve in the coming months.
Recent AI drops~\cite{OMC-26,OMC-26b,OMC-26c,MattAI-26} have indeed prompted us to post this preliminary version sooner than originally planned.

In this version, we introduce a new approximate-flow method, motivate its genesis, and apply it in its simplest form to deterministic Newton dynamics, cf.~Theorem~\ref{th:main}, covering in particular Coulomb interactions in 2D and a wide range of sub-Coulomb interactions in~3D, both attractive and repulsive. Several refinements of this result are postponed to a forthcoming completed version, as well as two major extensions:
\begin{enumerate}[---]
\item In the presence of velocity diffusion, our approach can be substantially refined and allows us to derive the 3D Vlasov-Poisson-Fokker-Planck equation for Coulomb interactions, both repulsive and attractive; see Theorem~\ref{th:main-diff}.
\smallskip\item In the specific case when the mean-field solution is a spatially homogeneous Maxwellian, further cancellations occur and our results can be largely improved to cover the 3D Coulomb case, both repulsive and attractive, even for the deterministic Newton dynamics; see Theorem~\ref{th:main-equ}.
\end{enumerate}
Our approximate-flow method originates in a slow digestion of our recent works~\cite{BDJ-24,DuJa-26}. The starting point was our realization in~\cite[Sections~6--7]{DuJa-26} that the likelihood ratio $H_N=F_N/f^{\otimes N}$ of the $N$-particle distribution $F_N$ with respect to chaos allows for a limiting dynamics that can be described quite simply as an infinite-dimensional kinetic equation in the space of functionals of the Gaussian fluctuation field, cf.~\eqref{eq:Gauss-Liouv}. This observation was made already in July~2026 and has guided our work since then. We were quite surprised to discover, in December 2026, that the same rather specific line of investigation had been picked up in the AI-generated manuscripts~\cite{OMC-26,OMC-26b,OMC-26c} recently dropped on \verb|GitHub|; see in particular~\cite[Theorem~1.3]{OMC-26b}.

\subsection*{Use of AI}
In preparing this manuscript, we used AI (\verb|GPT-5.6| and later \verb|GPT-6.3|) to polish some formulations and proofs, to optimize the exponents in the dispersive estimates of Proposition~\ref{prop:occ-det} in the low-dimensional case $d\le5$, and to investigate consequences of the convergence of the likelihood ratios on microscopic statistics (Corollary~\ref{cor:finer}(ii)).}

\bigskip
\section{Introduction}

\subsection{General overview}
We consider a system of $N\ge2$ exchangeable classical particles in phase space $\Dd:=\T^d\times\R^d$, interacting through a pairwise force kernel $K:\T^d\to\T^d$. Denoting by $Z_{i,N}=(X_{i,N},V_{i,N})$ the position and velocity of the particles, labeled by $1\le i\le N$, the dynamics is given by
\begin{equation*}
\left\{\begin{array}{ll}
dX_{i,N}=V_{i,N}\,dt,\\[1mm]
dV_{i,N}=\frac1{N-1}\sum_{j:j\ne i}^NK(X_{i,N}-X_{j,N})\,dt+\sqrt{2\alpha}\,dB_{i,N},
\end{array}\right.
\end{equation*}
where $\alpha\ge0$ and the $B_{i,N}$'s are independent Brownian motions.
The classical Newton dynamics is recovered in the deterministic case $\alpha=0$.
Switching to a statistical perspective, we consider a symmetric probability density~$F_N$ on the $N$-particle phase space $\Dd^N:=(\T^d\times\R^d)^N$, and the above system of SDEs then formally leads to the following Liouville equation,
\begin{equation}\label{eq:Liouville}
\partial_tF_N+\sum_{i=1}^N\Big(v_i\cdot\nabla_{x_i}F_N
+\frac1{N-1}\sum_{j: j\ne i}^NK(x_i-x_j)\cdot\nabla_{v_i}F_N\Big)
\,=\,\alpha\sum_{i=1}^N\Delta_{v_i}F_N.
\end{equation}
The associated mean-field equation for the one-particle density $f$ is the Vlasov equation
\begin{equation}\label{eq:Vlasov}
\partial_t f+v\cdot\nabla_x f
+(K\ast f)\cdot\nabla_v f
-\alpha\triangle_v f=0,
\end{equation}
where $(K\ast f)(x):=\int_\Dd K(x-x')f(x',v')\,dx'dv'$. A central challenge in mathematical physics has been to justify this mean-field approximation for unbounded forces, especially for Coulomb interactions, and to characterize the fluctuations around the limiting dynamics, which capture the leading stochastic finite-$N$ corrections.

In the sequel, motivated by our recent works~\cite{BDJ-24,DuJa-26}, we propose a quite different direction to approach the problem: comparing $F_N$ with the product mean-field law $f^{\otimes N}$, we shall characterize the limit of the likelihood ratios
\[H_N:=\frac{F_N}{f^{\otimes N}},\]
assuming $f>0$ for the moment for definiteness. As we shall see, this new type of result generalizes at once both the mean-field limit and the characterization of empirical fluctuations, but actually provides much more precise information on the behavior of the $N$-particle system with respect to chaos and in particular on microscopic correlations; see Corollary~\ref{cor:finer} below. For the mean-field limit alone, it suffices to show $\log H_N\ll N$ in $F_N$-probability.
 
In order to describe the limit of these likelihood ratios $H_N$, which are defined on different spaces as~$N$ varies, we first need to identify a suitable limiting framework. In~\cite[Section~6]{DuJa-26}, we expressed it through a hierarchy on the Fock space of limiting rescaled Hoeffding components, while the reformulation of this hierarchy in terms of Wiener-It\^o chaos in~\cite[Section~7]{DuJa-26} suggested a description as a functional of the Gaussian fluctuation field. This motivated a non-hierarchical approach, with a more direct comparison between the $N$-particle system and its Gaussian limit.

The starting point is the following: as $H_N$ is symmetric, it can be viewed as a functional of the empirical measure
\[\mu_N(z_{[N]}):=\frac1N\sum_{i=1}^N\delta_{z_i},\qquad z_{[N]}=(z_1,\ldots,z_N),\]
or more appropriately in this setting, as a functional of empirical fluctuations
\[W_{N,t}(z_{[N]}):=\sqrt N(\mu_N(z_{[N]})-f_t).\]
Under the reference law $f_t^{\otimes N}$, by the classical central limit theorem, the latter converges in law to a Gaussian field $W_t$,
\[W_{N,t}\Rightarrow W_t\quad\text{in $\Dc'(\Dd)$, under $f_t^{\otimes N}$},\]
where $W_t$ is an isonormal Gaussian field over $L^2_0(f_t):=\{h\in L^2(f_t):\int_\Dd hf_t=0\}$. More precisely, $W_t$ is a Gaussian random distribution on $\Dd$ characterized for all $h\in C^\infty_c(\Dd)$ by $\E_t[W_t(h)]=0$ and
\begin{equation}\label{eq:varWt-ext}
\Var_t[W_t(h)]=\int_\Dd\Big(h-\int_\Dd hf_t\Big)^2f_t.
\end{equation}
In this setting, we may naturally try to describe the limit of the likelihood ratios $H_N(t)$ through a Gaussian functional $H(t)\in L^1(\sigma(W_t))$. In fact, examining the Liouville equation for $H_N$, projecting it on smooth functionals of $W_{N}$, in the spirit of~\cite{Grunbaum-71,MischlerMouhot-13,CecchinNikolaev-25}, and taking the formal limit, we are led to expect the following {\it infinite-dimensional ``Gaussian Liouville equation''}:
\begin{equation}\label{eq:Gauss-Liouv}
\nabla_t^\Vl H+D^*((A_fW)H)=0,
\end{equation}
where $\nabla_t^\Vl$ is the covariant Vlasov derivative defined in Section~\ref{sec:Vlas-connection}, where $D$ is the Malliavin derivative on $L^1(\sigma(W))$, and where $A_f$ is the compact operator
\[A_fh(z):=\int_\Dd K_f(z,z')\,h(z')\,f(z')\,dz',\quad K_f(z,z'):=\big(K(x-x')-K\ast f(x)\big)\cdot\nabla_v\log f(z).\]
In order to prove the convergence of likelihood ratios,
\begin{equation}\label{eq:HN-conv-H}
H_N(t)\Rightarrow H(t)\qquad\text{under $f_t^{\otimes N}$,}
\end{equation}
we shall proceed by projecting the expected limiting dynamics~\eqref{eq:Gauss-Liouv} onto the finite-$N$ space and compare it directly with the $N$-particle Liouville flow~\eqref{eq:Liouville}: this is, in a nutshell, our new {\it approximate Liouville flow method}; see Section~\ref{sec:method}.

This approach allows us to cover fairly singular particle interactions, without microscopic cutoff. In the deterministic case~$\alpha=0$, it covers Coulomb interactions in 2D, for which we thus recover our recent result~\cite{DuJa-26}, but also a wide range of sub-Coulomb interactions in 3D, largely improving on~\cite{HaurayJabin-07,HaurayJabin-15,Grass-19,DuJa-26} for power singularities; see Theorem~\ref{th:main}.
For recent related results with microscopic cutoff, we refer to~\cite{FeistlHeldPickl-25,FeistlHeldPickl-26}.
In the diffusive case $\alpha>0$, our method further applies to Coulomb interactions in 3D, both repulsive and attractive, thus largely improving on~\cite{DuJa-26} and extending the recent results of~\cite{BJS-22,FW-26,JW-26a,JW-26b,JQWZ-26} beyond the sole repulsive case; see Theorem~\ref{th:main-diff}. However, we point out that our method requires a more precise structure on $K$ than in~\cite{DuJa-26}: the latter only required $K\in L^p$ for some $p$, while some bounds on $\nabla K$ are further needed here; in that sense, the two approaches really complement each other.

\subsection{Main results}
In the present preliminary version of this work, we focus on the deterministic case~$\alpha=0$ and we develop the simplest instance of our approximate flow method in this setting. Improvements and extensions of the method, in particular to the diffusive case $\alpha>0$, are announced in Section~\ref{sec:extensions} below and are postponed to a forthcoming completed version.

Our main result is the following justification of the limit~\eqref{eq:HN-conv-H} of likelihood ratios.
For simplicity, we restrict to short times and to exactly tensorized initial data, but both restrictions can be relaxed without substantial difficulty by an iteration argument, which is postponed to a forthcoming completed version of this work. The strong regularity assumptions~\eqref{eq:ass-f} on $f$ are for mere convenience and could also be partly relaxed.
In case of a power law $K(x)=\pm x|x|^{-\gamma-1}$ near the origin, the regularity assumptions on~$K$ in~\eqref{eq:ass-K0} reduce to
\begin{equation}\label{eq:exponent-max}
\gamma<\left\{\begin{array}{lll}
2-1/\sqrt2&:&d=2,\\
3d-\sqrt{6d^2-d}&:&3\le d\le5,\\
(d+1)/2&:&d\ge6.
\end{array}\right.
\end{equation}
We thus recover the 2D Coulomb case, first established in our recent work~\cite{DuJa-26} by a different method, and cover a wider range of sub-Coulomb interactions in 3D, namely $\gamma<9-\sqrt{51}\approx1,859$.
We expect that further refinements of our method could yield slight improvements in low dimensions $d\le5$, allowing in particular to reach the full range $\gamma<(d+1)/2$ for $d=5$. Note that the exponent $(d+1)/2$ is critical for our approach: at this threshold, the measure-valued solution of the Gaussian Liouville equation may become singular with respect to the law of $W_t$; see Remark~\ref{rem:SnoL2-singular} and Proposition~\ref{prop:S-L2}. In particular, the 3D Coulomb case is precisely at this threshold.

\begin{theor}[Limit of likelihood ratios]\label{th:main}
Let $\alpha=0$ and let $K$ satisfy
\begin{equation}\label{eq:ass-K0}
\left\{\begin{array}{lll}
d=2&:&K\in W^{a,1}(\T^d),~\text{for some $a>\frac1{\sqrt2}$},\\[2mm]
3\le d\le 5&:&K\in W^{1,b}(\T^d),~\text{for some $b>\frac{d}{3d+1-\sqrt{6d^2-d}}\in(\frac{2d}{d+3},\frac{2d}{d+2})$},\\
d\ge6&:&K\in W^{1,\frac{2d}{d+3}}(\T^d).
\end{array}\right.
\end{equation}
Let $F_N\in C_w(\R^+;\Pc\cap L^\infty(\Dd^N))$ be a bounded renormalized solution of the Liouville equation~\eqref{eq:Liouville}, and assume for simplicity that it is exactly chaotic initially: for some $f_\circ\in \Pc\cap L^\infty(\Dd)$,
\begin{equation}\label{eq:initial-chaos}
F_N^\circ=f_\circ^{\otimes N}.
\end{equation}
Let $f$ be a solution of the Vlasov equation~\eqref{eq:Vlasov} on some interval~$[0,T_0]$, with initial data $f_\circ$, such that
\begin{gather}\label{eq:ass-f}
f>0,\qquad f\in C^\infty([0,T_0]\times\Dd),\qquad
\sup_{t,x}\int_{\R^d}\langle v\rangle^m f_t(x,v)\,dv<\infty\quad\text{for all $m\ge0$},\\
\sup_{t,x,v}e^{c|v|^2}|D_{x,v}^\beta f_t(x,v)|<\infty,\quad |D_{x,v}^{\beta}\nabla_v\log f_t(x,v)|\lesssim\langle v\rangle\quad\text{for all $|\beta|\le d+5$},\nonumber
\end{gather}
where $\langle v\rangle=\sqrt{1+|v|^2}$.
Then there is $t_0\in(0,T_0]$ such that for all $0\le t\le t_0$ we have jointly
\[(H_N(t),W_{N,t})\Rightarrow (H(t),W_t)\quad\text{under $f(t)^{\otimes N}$},\]
where the limit $H\in C(0,T_0;L^1(\sigma(W))$ is the unique mild solution of the Gaussian Liouville equation~\eqref{eq:Gauss-Liouv} with initial data $H|_{t=0}=1$, in the sense of Definition~\ref{def:Gauss-Liouv-mild}.
\end{theor}

As an immediate corollary of this convergence of likelihood ratios, we can deduce the mean-field limit and characterize fluctuations. Note that propagation of chaos is established in total variation for marginals up to order $k=o(N)$, cf.~\eqref{eq:prop-chaos}.

\begin{cor}[Mean field and fluctuations]\label{cor:mf-fluct}
Under the assumptions of Theorem~\ref{th:main}, the following results hold.
\begin{enumerate}[(i)]
\item \emph{Mean-field limit:} For all~$0\le t\le t_0$ and $k\ge1$,
\[F_{N,k}(t)\to f_t^{\otimes k}\quad\text{in total variation}.\]
In fact, for any sequence $1\le k(N)\le N$ with $k(N)/N\to0$,
\begin{equation}\label{eq:prop-chaos}
d_{\TV}\big(F_{N,k(N)}(t)\,,\,f_t{}^{\otimes k(N)}\big)\to0,
\end{equation}
where $d_{\TV}$ is the total variation distance.
\smallskip\item \emph{Fluctuations:} For all $0\le t\le t_0$ and $s>d$,
\[W_{N,t}\Rightarrow\zeta_t\quad\text{in $H^{-s}(\Dd)$, under $F_N(t)$},\]
where $\zeta$ is the unique mild solution of the linearized Vlasov equation, in the sense of~\cite{DuJa-26},
\begin{equation}\label{eq:fluct-Vlas}
\left\{\begin{array}{l}
\partial_t\zeta+v\cdot\nabla_x\zeta+(K\ast f)\cdot\nabla_v\zeta+(K\ast\zeta)\cdot\nabla_vf=0,\\
\zeta|_{t=0}=W_\circ.
\end{array}\right.
\end{equation}
\end{enumerate}
\end{cor}

Yet, characterizing the limit of the likelihood ratios $H_N$ yields considerably more than the above mean-field and fluctuation results alone.
\begin{enumerate}[---]
\item For the mean-field limit, it actually suffices to show
\[\tfrac1N\log H_N(t)\to0\qquad\text{in $F_N(t)$-probability,}\]
cf.~\eqref{eq:change-meas} in the proof. This is obviously much weaker than characterizing the full limit of $H_N(t)$ under $f_t^{\otimes N}$. In particular, for power-law interactions $K(x)=\pm x|x|^{-\gamma-1}$, we may still expect the mean-field limit to hold at the threshold $\gamma=(d+1)/2$, even though the limiting likelihood ratio~$H(t)$ becomes ill-behaved.
\smallskip\item For the fluctuation result, it suffices to prove that any limit point $(Y_t,W_t)$ of $(H_N(t),W_{N,t})$ under~$f_t^{\otimes N}$ has conditional expectation $\E[Y_t\|W_t]=H(t)$ given by the solution $H(t)$ of the Gaussian Liouville equation~\eqref{eq:Gauss-Liouv}. In contrast, our result shows the stronger equality $Y_t=H(t)$ a.s., which means that empirical fluctuations entirely determine the limiting likelihood ratio.
\end{enumerate}
We can further deduce from Theorem~\ref{th:main} for instance the following much finer consequences, which illustrate what is gained by characterizing the full likelihood ratio:
\begin{enumerate}[---]
\item While the above fluctuation result implies
\[\liminf_Nd_{\TV}(F_N(t),f_t^{\otimes N})\ge d_{\TV}(\Law(\zeta_t),\Law(W_t)),\]
we show in item~(i) below that equality actually holds: in other words, to distinguish between $F_N$ and~$f^{\otimes N}$, observing empirical fluctuations is asymptotically as informative as observing the full particle configuration. Motivated by~\cite[Theorem~1]{OMC-26b}, we also characterize the limit of the total variation distance for $k$-particle marginals. This provides a sharp answer to the classical question of the \emph{size of chaos} in the sense of~\cite{PPS-19}: whenever $\Law(\zeta_t)\ne\Law(W_t)$, propagation of chaos in total variation holds if and only if $k=o(N)$.
\smallskip\item In item~(ii) below, we characterize microscopic statistics at a fixed time and show that the distribution of close particles under $F_N$ is asymptotically the same as under $f^{\otimes N}$. Regarding scalings, note that the distance from a typical particle to its nearest neighbor is $O(N^{-1/d})$, while the distance between the closest pair in the whole system is $O(N^{-2/d})$.
\end{enumerate}
The latter is in fact an instance of a more general phenomenon: the convergence of likelihood ratios in Theorem~\ref{th:main} allows to reduce the study of arbitrary, uniformly bounded observables under $F_N$ to their behavior under the product law $f^{\otimes N}$, while the effect of interactions is entirely encoded in the limit through the limiting likelihood ratio~$H(t)$.

\begin{cor}\label{cor:finer}
Under the assumptions of Theorem~\ref{th:main}, the following results hold.
\begin{enumerate}[(i)]
\item \emph{Total variation distance to chaos:} For all $t\in[0,t_0]$,
\begin{equation}\label{eq:conv-dTV}
d_{\TV}\big(F_{N}(t)\,,\,f_t^{\otimes N}\big)\to d_{\TV}\big(\Law(\zeta_t),\Law(W_t)\big),
\end{equation}
where $\zeta$ is the unique mild solution of the linearized Vlasov equation~\eqref{eq:fluct-Vlas}.
More generally, for any sequence $1\le k(N)\le N$ with $k(N)/N\to \theta\in[0,1]$,
\begin{equation}\label{eq:conv-dTV-FNk}
d_{\TV}\big(F_{N,k(N)}(t)\,,\,f_t{}^{\otimes k(N)}\big)\to d_{\TV}\Big(\Law\big(\sqrt\theta\zeta_t+\sqrt{1-\theta}W_t'\big),\Law(W_t)\Big),
\end{equation}
where $W_t'$ is a copy of $W_t$ independent of $\zeta_t$.
\smallskip\item \emph{Microscopic statistics:} For all $t\in[0,t_0]$, the marked point process of close pairs
\[\sum_{1\le i<j\le N}\delta_{(x_i,\,v_i,\,v_j,\,N^{2/d}(x_i-x_j))}\]
and the empirical fluctuation field $W_{N,t}$ converge jointly in law under $F_N(t)$ to $(\Pc_t,\zeta_t)$, where $\Pc_t$ is a Poisson point process on $\T^d\times(\R^d)^3$, independent of $\zeta_t$, with intensity
\[\tfrac12f_t(x,v)f_t(x,v')dxdvdv'dy.\]
Denoting by $D_N$ the minimal interparticle distance and by $D_{N,i}$ the distance from particle $i$ to its nearest neighbor,
\[D_N:=\min_{1\le i<j\le N}|x_i-x_j|,\qquad D_{N,i}:=\min_{1\le j\le N: j\ne i}|x_i-x_j|,\]
we further have for all $r\ge0$,
\begin{eqnarray}
F_N(t)\big(\{N^{2/d}D_N>r\}\big)&\to&\exp\Big(-\tfrac12|B|r^d\int_{\T^d}|\rho_t|^2\Big),\label{eq:lim-dN}\\
\frac1N\sum_{i=1}^N\mathds1_{N^{1/d}D_{N,i}>r}&\to&\int_{\T^d}\rho_te^{-|B|r^d\rho_t}\quad\text{in $F_N(t)$-probability},\label{eq:lim-dN(i)}
\end{eqnarray}
where $B$ is the unit ball and where $\rho_t(x)=\int_{\R^d}f_t(x,v)dv$ is the spatial density of $f_t$.
\end{enumerate}
\end{cor}

\subsection{Extensions}\label{sec:extensions}
We announce two further results that can be obtained by refining our approximate-flow method. Detailed proofs are postponed to a forthcoming completed version of this work; the range of singularities announced in the statements below was checked using~\verb|GPT-6.3|.

\subsubsection{Diffusive case}
In the presence of velocity diffusion, $\alpha>0$, our approach can be substantially refined thanks to hypoelliptic regularization: the Gaussian Liouville equation remains well-posed in that case, with $H(t)\in L^1(\sigma(W_t))$, for singularity exponents up to $\gamma<d/2+5/6$, thus including the 3D Coulomb case; see Remark~\ref{rem:S-diff/Maxw}(i). In order to exploit this gain in the approximate-flow method, however, we need to modify the construction in Section~\ref{sec:approx-flow} and include the direct $O(N^{-1})$ pair interactions in the approximate flow.

For power-law singularities, this allows to go largely beyond the range covered in~\cite{DuJa-26,NN-26}, and to derive in particular the 3D Vlasov-Poisson-Fokker-Planck equation for both repulsive and attractive interactions, thus extending the recent results of~\cite{BJS-22,FW-26,JW-26a,JW-26b,JQWZ-26} to the attractive case. Note that the full range $\gamma<d/2+5/6$ is only reached in dimensions $d\ge5$ for repulsive interactions.

\begin{theor}[Diffusive case]\label{th:main-diff}
Let $\alpha>0$ and let $K$ be odd, of the form $K(x)=\pm x|x|^{-\gamma-1}+K_0(x)$, with $K_0\in L^\infty(\T^d)$ and
\begin{equation}\label{eq:range-gamma-diff}
\gamma<\left\{\begin{array}{lll}
3/2&:&d=2,\\
54/25&:&d=3,\\
48/17&:&d=4,\\
d/2+5/6&:&d\ge5,~\text{repulsive},\\
(d+1)/2&:&d\ge5,~\text{attractive}.
\end{array}\right.
\end{equation}
Let $F_N\in C_w(\R^+;\Pc\cap L^\infty(\Dd^N))$ be a bounded renormalized solution of the Liouville equation~\eqref{eq:Liouville}, and assume for simplicity that it is exactly chaotic initially, in the sense of~\eqref{eq:initial-chaos} for some $f_\circ\in \Pc\cap L^\infty(\Dd)$. Let $f$ be a solution of the Vlasov equation~\eqref{eq:Vlasov} on some interval~$[0,T_0]$, with initial data~$f_\circ$, satisfying~\eqref{eq:ass-f}. When $\gamma>(d+1)/2$, further assume
\[e^{-c'|v|^2}\lesssim f_t(z)\lesssim e^{-c|v|^2}\qquad\text{for some $c'<2c$.}\]
Then there is $t_0\in(0,T_0]$ such that for all $0\le t\le t_0$ we have jointly
\[(H_N(t),W_{N,t})\Rightarrow (H(t),W_t)\quad\text{under $f(t)^{\otimes N}$},\]
where the limit $H\in C(0,T_0;L^1(\sigma(W))$ is the unique mild solution of the Gaussian Liouville equation~\eqref{eq:Gauss-Liouv} with initial data $H|_{t=0}=1$, in the sense of Definition~\ref{def:Gauss-Liouv-mild}.
\end{theor}

\subsubsection{Maxwellian case}
A further improvement is possible, both in the deterministic and diffusive settings, whenever the mean-field solution is a spatially homogeneous Maxwellian,
\begin{equation}\label{eq:ft=Maxw}
f_t(z)=M_{\beta_t}(z):=(\tfrac{\beta_t}{2\pi})^\frac d2e^{-\frac12\beta_t|v|^2},\qquad \beta_t^{-1}=\beta_\circ^{-1}+2\alpha t.
\end{equation}
Indeed, there is some cancellation in that case that ensures that the Gaussian Liouville equation remains well-posed, with $H(t)\in L^1(\sigma(W_t))$, for singularity exponents up to $\gamma<1+d/2$, thus including the 3D Coulomb case, cf.~Remark~\ref{rem:S-diff/Maxw}(ii).
In order to exploit this cancellation, we again need to include the direct $O(N^{-1})$ pair interactions into the construction of the approximate flow, and in 3D we further need to add a three-particle correction.

In particular, this allows to justify the 3D linearized Vlasov-Poisson dynamics for fluctuations around a Maxwellian, both repulsive and attractive, as well as its stochastic counterpart in the presence of velocity diffusion.

\begin{theor}[Maxwellian case]\label{th:main-equ}
Let $\alpha\ge0$ and let $K=-\nabla V$ for some even potential $V$, such that $K(x)=\pm x|x|^{-\gamma-1}+K_0(x)$ with $K_0\in L^\infty(\T^d)$ and
\[\gamma<\left\{\begin{array}{lll}
1+d/2&:&3\le d\le 4,\\
1+d/2&:&d\ge5,~\text{repulsive},\\
(d+1)/2&:&d\ge5,~\text{attractive}.
\end{array}\right.\]
Let $F_N\in C_w(\R^+;\Pc\cap L^\infty(\Dd^N))$ be a bounded renormalized solution of the Liouville equation~\eqref{eq:Liouville}, with chaotic initial data~\eqref{eq:initial-chaos} for some Maxwellian $f_\circ=M_{\beta_\circ}$, and let $f_t=M_{\beta_t}$ be the corresponding Maxwellian solution~\eqref{eq:ft=Maxw} of the Vlasov equation.
Then there is $t_0\in(0,T_0]$ such that for all $0\le t\le t_0$ we have jointly
\[(H_N(t),W_{N,t})\Rightarrow (H(t),W_t)\quad\text{under $M_{\beta_t}^{\otimes N}$},\]
where the limit $H\in C(0,T_0;L^1(\sigma(W))$ is the unique mild solution of the Gaussian Liouville equation~\eqref{eq:Gauss-Liouv} with initial data $H|_{t=0}=1$, in the sense of Definition~\ref{def:Gauss-Liouv-mild}.
\end{theor}

\begin{rem}[Fluctuations around Gibbs equilibrium]
In the deterministic case with interactions deriving from a repulsive potential $V$, our approach can further be adapted to describe fluctuations around Gibbs equilibrium~$M_{N,\beta}$ at sufficiently high temperature,
\[M_{N,\beta}\propto M_\beta^{\otimes N}\exp\bigg(-\frac{\beta}{N-1}\sum_{i<j}^NV(x_i-x_j)\bigg).\]
More precisely, consider a small chaotic perturbation
\begin{equation}\label{eq:init-fluc-Gibbs}
F_N^\circ\propto M_{N,\beta}\prod_{j=1}^N(1+\delta_N h(z_j)),\qquad h\in L^\infty(\Dd),\quad \int_{\Dd}hM_\beta=0,
\end{equation}
with $\delta_N=O(N^{-1/2})$, thus allowing for a perturbation at the same scale as empirical fluctuations. Taking advantage of the invariance of $M_{N,\beta}$, we then naturally consider likelihood ratios with respect to the latter, instead of $M_\beta^{\otimes N}$, and we can show
\begin{equation}\label{eq:conv-likelihood-MNbeta}
\Big(\frac{F_N(t)}{M_{N,\beta}},W_{N,t}\Big)\Rightarrow (H^\beta(t),W^\beta)\qquad\text{under $M_{N,\beta}$},
\end{equation}
where $W^\beta$ is the Gaussian field describing empirical fluctuations under $M_{N,\beta}$, and where $H^\beta$ solves the corresponding Gaussian Liouville equation. Assuming $\sqrt N\delta_N\to\lambda$, computing the limit of $F_N^\circ/M_{N,\beta}$ under $M_{N,\beta}$ yields
\[H^\beta|_{t=0}=\exp\big(\lambda W^\beta(h)-\tfrac12\lambda^2\E[W^\beta(h)^2]\big).\]
This result~\eqref{eq:conv-likelihood-MNbeta} can be established under the same assumptions as Theorem~\ref{th:main-equ}, thus covering in particular the 3D repulsive Coulomb case. Working relative to Gibbs equilibrium actually considerably simplifies the construction of the approximate flow.

As a consequence of this convergence~\eqref{eq:conv-likelihood-MNbeta} of likelihood ratios, we can now deduce $W_{N,t}\Rightarrow\zeta_t$ under~$F_N(t)$, where the limit $\zeta$ is a mild solution of the linearized Vlasov equation at $M_\beta$.
This substantially extends our recent work~\cite{DJ-26fl}, which was restricted to the regime $\delta_N\ll N^{-1}$. In addition, the present approach improves~\cite{DJ-26fl} in 3D from $\gamma<9/4$ to $\gamma<5/2$.
\end{rem}

\subsection{Approximate flow method}\label{sec:method}
We start by motivating the form of the Gaussian Liouville equation~\eqref{eq:Gauss-Liouv}.
In terms of the likelihood ratio $H_N=F_N/f^{\otimes N}$, the Liouville equation for~$F_N$ turns into the following,
\begin{equation}\label{eq:exactHN-pde}
\Big(\partial_t+\sum_{j=1}^NL_{f,j}\Big) H_N
+\frac1{N-1}\sum_{j\ne l}\Big(\bar K(x_j,x_l)\cdot\nabla_{v_j}+K_f(z_j,z_l)\Big)H_N=0,
\end{equation}
with $H_N|_{t=0}=1$, where
\[\bar K(x,x'):=K(x-x')-(K\ast f)(x),\]
and where we write $L_{f,j}$ for the mean-field transport-diffusion operator $L_f$ acting in the variables $x_j,v_j$,
\begin{equation}\label{eq:def-Lf}
L_{f}:=v\cdot\nabla_{x}
+K\ast f(x)\cdot\nabla_{v}
-\alpha\triangle_{v}-2\alpha\nabla_v\log f(z)\cdot\nabla_{v}.
\end{equation}
Using the correspondence between the Hoeffding and Wiener-It\^o decompositions in~\cite[Sections~6--7]{DuJa-26}, this equation~\eqref{eq:exactHN-pde} can easily be viewed as a finite-$N$ version of the infinite-dimensional Gaussian Liouville equation~\eqref{eq:Gauss-Liouv}.

To see this more concretely, let us specialize for the rest of this formal derivation to $\alpha=0$ and test the equation with a smooth cylinder~$g(\langle W_N,h\rangle)$, in the spirit of~\cite{Grunbaum-71,MischlerMouhot-13,CecchinNikolaev-25}: using the chain rule, we find
\begin{multline}\label{eq:exactHN-pde-weak}
\frac{d}{dt}\int_{\Dd^N}g(\langle W_N,h\rangle)\,H_Nf^{\otimes N}-\int_{\Dd^N}\big\langle W_N,(\partial_t+L_f-A_f^*)h\big\rangle\,g'(\langle W_N,h\rangle)\,H_Nf^{\otimes N}\\
=\int_{\Dd^N}R_N(h)\,g'(\langle W_N,h\rangle)\,H_Nf^{\otimes N},
\end{multline}
with the remainder term
\[R_N(h):=\frac1{\sqrt N(N-1)}\sum_{j\ne l}\Big(\bar K(x_j,x_l)\cdot\nabla_vh(z_j)+(A_f^*h)(z_l)\Big).\]
Adding $A_f{}^*h$ in the latter precisely ensures that each term in the sum is centered in both variables with respect to~$f$. By orthogonality, we thus find $R_N(h)=O(N^{-1/2})$ in $L^2(f^{\otimes N})$ if $K\in L^2$, and actually by interpolation $R_N(h)=o(1)$ in $L^1(f^{\otimes N})$ whenever $K\in L^{4/3}$.
Formally passing to the limit in~\eqref{eq:exactHN-pde-weak}, assuming that $(H_N,W_N)\Rightarrow(H,W)$ under $f^{\otimes N}$ and that we have enough uniform integrability for~$H_N$, we would then obtain
\[\frac{d}{dt}\E[g(W(h))H]-\E\Big[W\big((\partial_t+L_f-A_f^*)h\big)\,g'(W(h))\,H\Big]=0.\]
Rewriting this in Malliavin-calculus notation, we precisely recognize the weak formulation of the Gaussian Liouville equation~\eqref{eq:Gauss-Liouv}; see Section~\ref{sec:Vlas-connection}.

The lack of suitable a priori estimates on the likelihood ratios $H_N$ beyond their normalization in~$L^1(f^{\otimes N})$ prevents us from directly justifying the above limit. This difficulty was already central in~\cite{BDJ-24,DuJa-26} and was precisely the motivation for developing our duality method in~\cite{BDJ-24}. In the present setting, a non-hierarchical version of the duality method could be devised to obtain the desired convergence in the case $K\in L^2$; details are postponed to a separate note.
The square-integrability restriction in this duality argument originates from the fact that the weak formulation of the {\it dual} Liouville equation involves
\[I_{2,N}(K_f):=\frac1N\sum_{j\ne l}K_f(z_j,z_l).\]
For $K\in L^2$, this second-order degenerate U-statistic converges in law under $f^{\otimes N}$ to the second-order Wiener-It\^o integral $I_2(K_f)$, which requires $K_f\in L^2(f^{\otimes2})$.

Yet, as we already noticed in~\cite{DuJa-26}, this square-integrability condition is largely an artefact of working at the level of weak formulations, or equivalently at the level of generators. Indeed, iterating the Duhamel formula for the Gaussian Liouville equation~\eqref{eq:Gauss-Liouv}, we find that the kernel $K_f$ only enters the expression for the limiting flow through its time average along the linearized mean-field dynamics,
\begin{equation}\label{eq:def-S(t)}
S_t=\int_0^tB_{t,s}^{\otimes2}K_{f_s}\,ds,
\end{equation}
where $B_{t,s}$ is the linearized mean-field propagator
\begin{equation}\label{eq:Bts-def}
(\partial_t+L_{f_t}+A_{f_t})B_{t,s}=0\quad\text{for $t\ge s$},\qquad B_{s,s}=\Id.
\end{equation}
The relevant square-integrability condition for the well-posedness of~\eqref{eq:Gauss-Liouv} thus only concerns this time-averaged kernel, namely $S\in L^1_tL^2(f^{\otimes2})$. The gain due to time averaging is substantial: this condition holds whenever $K\in H^{-1/2}(\T^d)$ if $\alpha=0$, or $K\in H^{-5/6}(\T^d)$ if $\alpha>0$; see Section~\ref{sec:integ-S}.

In order to exploit this gain, we shall bypass the passage to the limit in the weak formulation of the Liouville equation and directly compare the finite-$N$ and limiting flows.
To this aim, we start from an explicit Wick series for the limiting flow~\eqref{eq:Gauss-Liouv} and we construct an {\it approximate} finite-$N$ solution~$\tilde H_N$ of~\eqref{eq:exactHN-pde} by replacing Wiener-It\^o integrals in this expression by their finite-$N$ Hoeffding counterparts, and by suitably approximating $S_t$. By $L^1$ contraction for the Liouville equation, we are then reduced to estimating the defect of this approximate solution $\tilde H_N$ in~\eqref{eq:exactHN-pde} in $L^1(f^{\otimes N})$. In particular, we reduce the problem to a number of interaction estimates under the product law $f^{\otimes N}$, without need for any additional integrability of $H_N$; see Proposition~\ref{prop:red-main}.

\section{Preliminaries: Gaussian Liouville equation}

\subsection{Gaussian limit framework}
Throughout this section, we assume~\eqref{eq:ass-f} and $K\in L^1(\T^d)$.
For each $t\in[0,T_0]$, let $W_t$ be an isonormal Gaussian field on the real Hilbert space
\[L_0^2(f_t)=\Big\{h\in L^2(f_t):\int_\Dd hf_t=0\Big\}.\]
In other words, $\{W_t(h):h\in L^2_0(f_t)\}$ is a centered Gaussian family, linear in $h$, with covariance $\E_t[W_t(h)W_t(g)]=\int_\Dd hgf_t$, and we can extend $W_t$ to all of $L^2(f_t)$ by centering its argument, cf.~\eqref{eq:varWt-ext}.
We denote by $\E_t$ the expectation with respect to the law of $W_t$ and we set $L^p(\Omega_t):=L^p(\sigma(W_t))$.
To compare different times and define measurability and continuity in these varying spaces, we may realize~$W_t$ through $W_t(h)=W_*(\sqrt f{}_t h)$ for $h\in L^2_0(f_t)$, with a single isonormal field $W_*$ over $L^2(\Dd)$.

We refer e.g.\@ to~\cite{Nualart2006,Nourdin-Peccati-12} for standard Malliavin calculus in this setting.
Let $I_m^t:L^2_0(f_t)^{\otimes m}\to L^2(\Omega_t)$ be the multiple Wiener-It\^o integral of order $m$: we recall $I_0^t(c)=c$ for $c\in\R$, $I_1^t(h)=W_t(h)$ for $h\in L^2_0(f_t)$, and for symmetric kernels $h_m$ and $g_n$,
\begin{equation}\label{eq:Ito-isometry}
\E[I_m^t(h_m)I_n^t(g_n)]=\mathds1_{m=n}m!\int_{\Dd^m} h_mg_mf_t^{\otimes m}.
\end{equation}
Every $F\in L^2(\Omega_t)$ admits a unique chaos expansion $F=\sum_{m\ge0}I_m^t(h_m)$ with symmetric kernels~$h_m\in L^2_0(f_t)^{\otimes m}$.
For a smooth cylinder $G_t=g(W_t(h_1),\ldots,W_t(h_m))$ with $g\in C_b^\infty(\R^m)$ and $h_j\in L^2_0(f_t)$, its Malliavin derivative is defined by
\[D_tG_t=\sum_{j=1}^m(\partial_jg)(W_t(h_1),\ldots,W_t(h_m))\,h_j.\]
This is a closable operator $L^2(\sigma(W_t))\to L^2(\sigma(W_t);L^2_0(f_t))$, and we denote by $D_t^*$ its densely-defined adjoint.
%For a Hilbert-Schmidt operator $A$ with kernel $H\in L^2_0(f_t)^{\otimes2}$,
%\begin{equation}\label{eq:divergence}
%D_t^*(AW_t)=I_2^t(\Sym H),\qquad
%D_t^*(G AW_t)=G I_2^t(\Sym H)-\langle AW_t,D_tG\rangle_{\Hc_t}.
%\end{equation}

\subsection{Vlasov connection}\label{sec:Vlas-connection}
As the reference space $L^2(f_t)$ varies with $t$, note that
\begin{equation}\label{eq:dt-prodL2}
\frac{d}{dt}\int_\Dd g(t)h(t)f_t=\int_\Dd (\partial_tg+L_f^*g)(t)h(t)f_t+\int_\Dd g(t)(\partial_th+L_fh)(t)f_t,
\end{equation}
with
\begin{eqnarray*}
L_f&=&v\cdot\nabla_x+K\ast f(x)\cdot\nabla_v-\alpha\triangle_v-2\alpha\nabla_v\log f(z)\cdot\nabla_v,\\
L_f^*&=&v\cdot\nabla_x+K\ast f(x)\cdot\nabla_v+\alpha\triangle_v.
\end{eqnarray*}
We lift these derivatives to the Gaussian spaces by acting on each Wiener-It\^o coefficient separately: for smooth time-dependent kernels,
\begin{eqnarray*}
\nabla_t^\Vl I_m^t(h_m(t))&:=&I_m^t\Big(\Big(\partial_t+\sum_{j=1}^mL_{f,j}\Big)h_m(t)\Big),\\
\nabla_t^{\Vl,*} I_m^t(h_m(t))&:=&I_m^t\Big(\Big(\partial_t+\sum_{j=1}^mL_{f,j}^*\Big)h_m(t)\Big),
\end{eqnarray*}
where $L_{f,j},L_{f,j}^*$ stand for $L_f,L_f^*$ acting in the variables $x_j,v_j$. By orthogonality and by~\eqref{eq:dt-prodL2}, we thus have
\begin{equation}\label{eq:connection-dual}
\frac{d}{dt}\E_t[GH]=\E_t[G(\nabla_t^\Vl H)]+\E_t[(\nabla_t^{\Vl,*} G)H].
\end{equation}
On a smooth cylinder $G_t=g_t(W_t(h_1),\ldots,W_t(h_m))$, with time-dependent $h_j\in L^2(f_t)$, these connections take the explicit form
\begin{equation}\label{eq:nablaVl-cyl}
\nabla_t^\Vl G_t=(\partial_tg_t)+\sum_{j=1}^m(\partial_jg_t)\,W_t((\partial_t+L_f)h_j)-\alpha\sum_{j,k=1}^m(\partial_{jk}g_t)\int_\Dd\nabla_vh_j\cdot\nabla_vh_k\,f_t,
\end{equation}
where derivatives of $g_t$ are implicitly evaluated at $(W_t(h_1),\ldots,W_t(h_m))$, and a similar expression holds for $\nabla_t^{\Vl,*}$ with $L_f$ replaced by $L_f^*$ and with the sign of the last term reversed.

In these terms, using~\eqref{eq:connection-dual}, the Gaussian Liouville equation~\eqref{eq:Gauss-Liouv} is understood weakly as follows, for a bounded smooth cylinder $G_t=g_t(W_t(h_1),\ldots,W_t(h_m))$,
\begin{equation}\label{eq:Gauss-Liouv-weak}
\frac{d}{dt}\E_t[H(t)G_t]=\E_t\Big[H(t)\Big(\nabla_t^{\Vl,*}G_t-\sum_{j=1}^m(\partial_jg_t)\,W_t(A_{f_t}^*h_j)\Big)\Big].
\end{equation}

\subsection{Mild solution of the Gaussian Liouville equation}
Viewing the Gaussian Liouville equation~\eqref{eq:Gauss-Liouv} as a transport equation in the space of Gaussian functionals, we can solve it by the method of characteristics.

We first derive a mild formulation of this equation by duality, using the backward linearized mean-field flow.
Let $B_{t,s}:L^2(f_s)\to L^2(f_t)$ denote the linearized mean-field propagator~\eqref{eq:Bts-def}. By~\eqref{eq:dt-prodL2}, the adjoint $B_{t,s}^*$ is the backward propagator
\begin{equation}\label{eq:Bts*}
(\partial_s+L_{f_s}^*-A_{f_s}^*)B_{t,s}^*=0\quad\text{for $s\le t$},\qquad B_{t,t}^*=\Id.
\end{equation}
We refer e.g.\@ to~\cite[Lemma~5.4]{DuJa-26} for well-posedness of these propagators; this follows from basic properties of the evolution generated by the transport-diffusion operator $L_f$, together with the boundedness of~$A_f$: for $h\in L^2_0(f_t)$,
\[\|A_{f_t}h\|_{L^2(f_t)}=\|K\ast(hf_t)\cdot\nabla_v\log f_t\|_{L^2(f_t)}\lesssim\|K\|_{L^1}\|h\|_{L^2(f_t)}.\]
Testing~\eqref{eq:Gauss-Liouv-weak} with $G_s=e^{iW_s(B_{t,s}^*h_t)}$, and using~\eqref{eq:nablaVl-cyl} and~\eqref{eq:Bts*}, we find
\[\frac{d}{ds}\E_s\big[H(s)e^{iW_s(B_{t,s}^*h_t)}\big]=-\alpha\|\nabla_vB_{t,s}^*h_t\|_{L^2(f_s)}^2\,\E_s\big[H(s)e^{iW_s(B_{t,s}^*h_t)}\big].\]
This leads us to define the following notion of mild solutions of the Gaussian Liouville equation.

\begin{defin}\label{def:Gauss-Liouv-mild}
A mild solution of~\eqref{eq:Gauss-Liouv} on $[0,T_0]$, with initial data $H_\circ\in L^1(\Omega_0)$, is an element $H\in C(0,T_0;L^1(\Omega))$ with $H(0)=H_\circ$, such that for all $0\le s\le t\le T_0$ and $h\in L^2_0(f_t)$,
\begin{equation}\label{eq:mild-sol}
\E_t\big[H(t)e^{iW_t(h)}\big]=\E_s\big[H(s)e^{iW_s(B_{t,s}^*h)}\big]\exp\Big(-\alpha\int_s^t\|\nabla_vB_{t,r}^*h\|_{L^2(f_r)}^2dr\Big).
\end{equation}
\end{defin}

By the energy estimate for the propagator~\eqref{eq:Bts*}, we emphasize that this definition always makes sense for merely $H\in C(0,T_0;L^1(\Omega))$, while the weak formulation~\eqref{eq:Gauss-Liouv-weak} a priori requires additional integrability $\E[|H(t)||W_t(h)|]<\infty$.
As the following shows, there always exists a unique mild solution whenever the time-averaged kernel~\eqref{eq:def-S(t)} is square-integrable. The proof proceeds by solving the equation by the method of characteristics in the space of Gaussian functionals.

\begin{lem}[Gaussian Liouville flow]\label{lem:GaussLiouv}
Let $\alpha\ge0$, $K\in L^1(\T^d)$, and assume for all $0\le s\le t\le T_0$,
\begin{gather}
\Sym(S_{t,s})\in L^2(f_t^{\otimes2}),\qquad S_{t,s}:=\int_s^tB_{t,r}^{\otimes2}K_{f_r}dr,\label{eq:Sts-L2-ass}\\
\|\Sym(S_{t,s})\|_{L^2(f_t^{\otimes2})}\to0\quad\text{uniformly as $t-s\to0$.}\nonumber
\end{gather}
Then, for all $0\le s\le t\le T_0$ and all $H(s)\in L^1(\Omega_s)$, there exists a unique $H(t)\in L^1(\Omega_t)$ satisfying~\eqref{eq:mild-sol} for all $h\in L^2_0(f_t)$, and the solution operators
\[\Uc_{t,s}:L^1(\Omega_s)\to L^1(\Omega_t):H(s)\mapsto H(t)\]
constitute a strongly continuous family of Markov operators.
In particular, $H(t)=\Uc_{t,0}H_\circ$ is the unique mild solution of~\eqref{eq:Gauss-Liouv} on $[0,T_0]$ with initial data $H_\circ\in L^1(\Omega_0)$.
\end{lem}

\begin{proof}
The energy identity for~\eqref{eq:Bts*} yields, for $h\in L^2_0(f_t)$ and $0\le s\le t\le T_0$,
\begin{equation}\label{eq:energy-B}
\|B_{t,s}^*h\|_{L^2(f_s)}^2+2\alpha\int_s^t\|\nabla_vB_{t,r}^*h\|_{L^2(f_r)}^2\,dr\,=\,\|h\|_{L^2(f_t)}^2-2\int_s^t\langle B_{t,r}^*h,A_{f_r}^*B_{t,r}^*h\rangle_{L^2(f_r)}dr,
\end{equation}
and we may thus define a bounded nonnegative operator $R_{t,s}$ on $L^2_0(f_t)$ by
\begin{equation}\label{eq:R-def}
\langle R_{t,s}h,g\rangle_{L^2(f_t)}
 :=2\alpha\int_s^t\langle \nabla_vB_{t,r}^*h,\nabla_vB_{t,r}^*g\rangle_{L^2(f_r)}dr.
\end{equation}
In these terms, consider the `transported' Gaussian field
\[Z_{t,s}(h):=W_s(B_{t,s}^*h)+W_t'(R_{t,s}^{1/2}h),\qquad h\in L^2_0(f_t),\]
where $W_t'$ is a copy of $W_t$ independent of $W_s$. With this definition, by the Gaussian formula for the characteristic function, the mild identity~\eqref{eq:mild-sol} reads exactly
\begin{equation*}
\E_t[H(t)e^{iW_t(h)}]=\E_s\E'_t[H(s)e^{iZ_{t,s}(h)}],
\end{equation*}
where $\E'_t$ is the expectation with respect to $W_t'$.
Applying this to finite linear combinations of $h$'s and using Fourier transform, we deduce for any bounded cylindrical functional $G$,
\begin{equation}\label{eq:HG-tsport-Mall}
\E_t[H(t)G(W_t)]=\E_s\big[H(s)\E_t'[G(Z_{t,s})]\big].
\end{equation}

We now wish to extend the map $G(W_t)\mapsto \E_t'[G(Z_{t,s})]$ to $L^\infty(\Omega_t)$, which requires us to check independence of the choice of representative of $G$. To this aim, let us examine the covariance operator~$M_{t,s}$ of $Z_{t,s}$ on $L^2_0(f_t)$. By the energy identity~\eqref{eq:energy-B}, it can be written as
\[M_{t,s}=B_{t,s}B_{t,s}^*+R_{t,s}=\Id_{L^2_0(f_t)}-2\int_s^tB_{t,r}\Sym(A_{f_r})B_{t,r}^*\,dr=\Id_{L^2_0(f_t)}-2\Sym(S_{t,s}).\]
Since $M_{t,t}=\Id$ and
\[|\partial_s\langle M_{t,s}h,h\rangle_{L^2(f_t)}|=2|\langle A_{f_s}B_{t,s}^*h,B_{t,s}^*h\rangle_{L^2(f_s)}|\le2\|A_{f_s}\|_{\op}\langle M_{t,s}h,h\rangle_{L^2(f_t)}\lesssim\langle M_{t,s}h,h\rangle_{L^2(f_t)},\]
Gronwall's inequality ensures that $M_{t,s}$ is boundedly invertible. In addition, assumption~\eqref{eq:Sts-L2-ass} ensures that the operator $M_{t,s}-\Id_{L^2_0(f_t)}$ is Hilbert-Schmidt. The Feldman-H\'ajek criterion then ensures that the laws of $Z_{t,s}$ and $W_t$ are equivalent. As a consequence, the map $G(W_t)\mapsto \E_t'[G(Z_{t,s})]$ does not depend on the representative of $G$ and can be extended to a positive contraction $\mathcal T_{s,t}:L^\infty(\Omega_t)\to L^\infty(\Omega_s)$ preserving constants.
Moreover, note that splitting the integral in~\eqref{eq:R-def} yields
\[R_{t,s}=R_{t,r}+B_{t,r}R_{r,s}B^*_{t,r},\qquad 0\le s\le r\le t\le T_0,\]
which ensures the evolution property
\[\mathcal T_{s,t}=\mathcal T_{s,r}\mathcal T_{r,t}.\]
Since $\mathcal T_{s,t}$ is weakly-* continuous on $L^\infty(\Omega)$, it admits a preadjoint $\Uc_{t,s}:L^1(\Omega_s)\to L^1(\Omega_t)$, which then constitutes an evolution family of positive mass-preserving contractions. By~\eqref{eq:HG-tsport-Mall}, $H(t)=\Uc_{t,s}H(s)$ is precisely the unique solution of~\eqref{eq:mild-sol}. Finally, strong continuity easily follows from the continuity property in assumption~\eqref{eq:Sts-L2-ass}.
\end{proof}

\begin{rem}\label{rem:SnoL2-singular}
Even without assumption~\eqref{eq:Sts-L2-ass}, the Gaussian Liouville equation~\eqref{eq:Gauss-Liouv} with initial data $H_\circ=1$ always admits a measure-valued mild solution, which is given at time~$t$ by the law of $Z_{t,0}$. Nevertheless, by the Feldman-H\'ajek criterion, the above calculation shows that this law is singular with respect to the law of $W_t$ whenever $\Sym(S_{t,0})\notin L^2(f_t^{\otimes2})$, in which case the likelihood ratio $H(t)$ no longer exists in $L^1(\Omega_t)$.
\end{rem}

\subsection{Explicit expression for the mild flow}\label{sec:explicitS}
We now turn to the representation of the mild solution~$H(t)$ of the Gaussian Liouville equation~\eqref{eq:Gauss-Liouv}, which we shall rely on to construct an approximate finite-$N$ flow. On finite Wiener chaoses, recall the definitions of the Wick products and of second-quantized propagators,
\[I_m^t(h_m)\diamond I_n^t(g_n):=I_{m+n}^t(h_m\otimes g_n),\qquad\Gamma(B_{t,s})I_m^s(h_m):=I_m^t(B_{t,s}^{\otimes m}h_m),\]
and define the Wick exponential $\exp^\diamond(F)=\sum_{n\ge0}\frac1{n!}F^{\diamond n}$ whenever the series converges.
In these terms, we obtain the following.

\begin{lem}\label{lem:H-explicit}
Let $\alpha\ge0$, $K\in L^1(\T^d)$, and assume~\eqref{eq:Sts-L2-ass}. Then there is some~$t_0>0$ such that for all $0\le s\le t\le T_0$ with~$t-s\le t_0$ the mild solution of~\eqref{eq:Gauss-Liouv} satisfies
\begin{equation}\label{eq:Hflow-explicit}
H(t)=\exp^\diamond(-I_2^t(S_{t,s}))\diamond\Gamma(B_{t,s})H(s),
\end{equation}
where the exponential series is convergent in $L^2(\Omega_t)$.
\end{lem}

\begin{proof}
Since the mild flow is an $L^1$ contraction, by the density of finite sums of Wiener chaoses in~$L^1(\Omega_s)$, it suffices to prove~\eqref{eq:Hflow-explicit} for some fixed $H(s)=I_m^s(h_m)$. In this case, the right-hand side of~\eqref{eq:Hflow-explicit} reads
\[F_t:=\exp^\diamond(-I_2^t(S_{t,s}))\diamond\Gamma(B_{t,s})I_m^s(h_m)=\sum_{n\ge0}\frac{(-1)^n}{n!}I_{2n+m}^t(S_{t,s}^{\otimes n}\otimes B_{t,s}^{\otimes m}h_m).\]
By the Wiener-It\^o isometry~\eqref{eq:Ito-isometry}, the norm of the $n$th term is bounded by
\[\tfrac{1}{n!}\|I_{2n+m}^t(S_{t,s}^{\otimes n}\otimes B_{t,s}^{\otimes m}h_m)\|_{L^2(\Omega_t)}\lesssim\tfrac{\sqrt{(2n+m)!}}{n!}\|S_{t,s}\|_{L^2(f_t^{\otimes2})}^n\|B_{t,s}\|^m_{\op}\|h_m\|_{L^2(f_s^{\otimes m})},\]
which is summable provided $\|S_{t,s}\|_{L^2(f_t^{\otimes2})}<\frac12$. Testing the series with a Gaussian Fourier mode, and using that
\begin{equation}\label{eq:gauss-fourier-decomp}
\E_t[I_\ell^t(g_\ell)e^{iW_t(h)}]=i^\ell\langle g_\ell,h^{\otimes\ell}\rangle_{L^2(f_t^{\otimes\ell})}\exp\big(-\tfrac12\|h\|_{L^2(f_t)}^2\big),
\end{equation}
we obtain
\[\E_t[F_te^{iW_t(h)}]=i^{m}\langle h_m,(B_{t,s}^*h)^{\otimes m}\rangle_{L^2(f_s^{\otimes m})}\exp\Big(\langle h,S_{t,s}h\rangle_{L^2(f_t)}-\tfrac12\|h\|_{L^2(f_t)}^2\Big).\]
By the energy identity~\eqref{eq:energy-B}, this can be rewritten as
\[\E_t[F_te^{iW_t(h)}]=i^{m}\langle h_m,(B_{t,s}^*h)^{\otimes m}\rangle_{L^2(f_s^{\otimes m})}\exp\Big(-\tfrac12\|B_{t,s}^*h\|_{L^2(f_s)}^2-\alpha\int_s^t\|\nabla_vB_{t,r}^*h\|_{L^2(f_r)}^2dr\Big),\]
and thus, using~\eqref{eq:gauss-fourier-decomp} again, with $H(s)=I_m^s(h_m)$,
\[\E_t[F_te^{iW_t(h)}]=\E_s\big[H(s)e^{iW_s(B_{t,s}^*h)}\big]\exp\Big(-\alpha\int_s^t\|\nabla_vB_{t,r}^*h\|_{L^2(f_r)}^2dr\Big).\]
This coincides with the right-hand side of~\eqref{eq:mild-sol}, and we conclude $F_t=H(t)$.
\end{proof}

\subsection{Estimates on the time-averaged kernel}\label{sec:integ-S}
We now turn to the square-integrability condition~\eqref{eq:Sts-L2-ass} for the time-integrated kernels, focussing on the deterministic case $\alpha=0$. This refines~\cite[Lemma~5.5]{DuJa-26} and reaches the endpoint announced in~\cite[Remark~5.3]{DuJa-26}. We refer to Remark~\ref{rem:S-diff/Maxw} below for the corresponding improved result in the diffusive case $\alpha>0$ or in the specific case of a Maxwellian mean-field solution.

\begin{prop}[Critical $L^2$ regularity]\label{prop:S-L2}
Let $\alpha=0$, $K\in L^1\cap H^{-1/2}(\T^d)$, and let the Vlasov solution~$f$ satisfy~\eqref{eq:ass-f}. Then, for all $0\le s\le t\le T_0$, the time-averaged kernel $S_{t,s}=\int_s^tB_{t,r}^{\otimes2}K_{f_r}dr$ satisfies
\begin{equation}\label{eq:main-L2}
 \|S_{t,s}\|_{L^2(f_t^{\otimes2})}\lesssim \sqrt{t-s},\qquad 0\le s\le t\le T_0.
\end{equation}
\end{prop}

In order to prove this estimate, we rely on velocity averaging. In~\cite[Lemma~5.5]{DuJa-26}, we treated the mean-field force term $(K\ast f)\cdot\nabla_v$ as a source term. Yet, to gain a full half derivative, it must be treated non-perturbatively. More precisely, we use the following velocity averaging lemma for smooth force fields, which is a simple variant of~\cite{BJ}.

\begin{lem}\label{lem:berthelin}
Let $F\in C(0,T_0;C^2(\T^d))$, consider a time interval $I=[a,b]\subset[0,T_0]$, and for $h_b\in L^2(\Dd)$ let $h$ solve
\begin{equation*}
\big(\partial_t+v\cdot\nabla_x+F(t,x)\cdot\nabla_v\big)h(t)=0\quad\text{on $I$},\qquad h|_{t=b}=h_b.
\end{equation*}
Then, for any test function $\phi$ satisfying $\langle v\rangle^m\phi\in L^\infty$ and $\langle v\rangle^m(\partial_t+v\cdot\nabla_x+F(t,x)\cdot\nabla_v)\phi\in L^\infty$ for some $m>d/2$, we have
\[\Big\|\int_{\R^d} \phi(\cdot,v)h(\cdot,v)\,dv\Big\|_{L^2(I;H^{1/2}(\T^d))}\lesssim\|h_b\|_{L^2(\Dd)}.\]
\end{lem}

With this averaging lemma at hand, we can now turn to the proof of Proposition~\ref{prop:S-L2} in the deterministic case $\alpha=0$.

\begin{proof}[Proof of Proposition~\ref{prop:S-L2}]
Next to $B_{t,s}$, we consider the mean-field transport propagator $U_{t,s}$, which solves the same equation without the compact operator $A_f$,
\[(\partial_t+L_{f_t})U_{t,s}=0,\qquad U_{s,s}=\Id.\]
In terms of the mean-field characteristics $Z_{s,t}(z)=(X_{s,t}(z),V_{s,t}(z))$ defined by
\begin{equation*}
\partial_sX_{s,t}=V_{s,t},\qquad \partial_sV_{s,t}=(K\ast f_s)(X_{s,t}),\qquad Z_{t,t}(z)=z,
\end{equation*}
we have $U_{t,s}h=h\circ Z_{s,t}$. As $(Z_{s,t})_*f_t=f_s$, this defines an isometry $L^2(f_s)\to L^2(f_t)$, with inverse $U_{t,s}^{-1}=U_{s,t}$. We split the proof into two steps: we first estimate the time-averaged kernel along this mean-field transport flow, and then turn to the full linearized flow.

\medskip\noindent
{\bf Step~1:} Proof that
\[\sup_{z_0\in\Dd}\|P_{t,s}(\cdot,z_0)\|_{L^2(f_t)}\lesssim\sqrt{t-s},\qquad P_{t,s}:=\int_s^tU_{t,r}^{\otimes2}K_{f_r}\,dr.\]
Indeed, in terms of mean-field characteristics, we can write
\[P_{t,s}(\cdot,z_0)=\int_s^tU_{t,r}\big(G_{r}^{t,z_0}\cdot\nabla_v\log f_r\big)\,dr,\qquad G_{r}^{t,z_0}(x):=K(x-X_{r,t}(z_0))-K\ast f_r(x).\]
Testing with $h_t\in L^2(f_t)$ and using $U_{r,t}\sqrt f{}_t=\sqrt f{}_r$, we get from Lemma~\ref{lem:berthelin},
\begin{eqnarray*}
\int_\Dd h_tP_{t,s}(\cdot,z_0)f_t
&=&\int_s^t\int_{\T^d}G_r^{t,z_0}(x)\cdot\Big(\int_{\R^d}(\sqrt f{}_r\nabla_v\log f_r)(z)\,U_{r,t}(h_t\sqrt f{}_t)(z)\,dv\Big)dxdr\\
&\lesssim&\|G^{t,z_0}\|_{L^2(s,t;H^{-1/2}(\T^d))}\|h_t\|_{L^2(f_t)},
\end{eqnarray*}
and the claim follows by duality.

\medskip\noindent
{\bf Step~2:} Conclusion.\\
Duhamel's formula reads
\[S_{t,s}=P_{t,s}-\int_s^tB_{t,r}^{\otimes2}(A_{f_r,1}+A_{f_r,2})P_{r,s}\,dr.\]
By the result of Step~1 and by the boundedness of $B_{t,r}$ and of $A_{f}$ on $L^2(f)$, the conclusion follows.
\end{proof}

\begin{rem}\label{rem:S-diff/Maxw}
In view of Theorems~\ref{th:main-diff} and~\ref{th:main-equ}, we briefly mention how the above integrability result improves in the diffusive case $\alpha>0$ and in the case of a Maxwellian mean-field solution.
\begin{enumerate}[(i)]
\item \emph{Diffusive case:} In the case with velocity diffusion, $\alpha>0$, combining velocity averaging with hypoelliptic regularization, condition~\eqref{eq:Sts-L2-ass} can be shown to hold whenever $K\in L^1(\T^d)\cap H^{-5/6}(\T^d)$. The additional gain of one third of a derivative is indeed related to the fact that at spatial frequency $k$ the velocity diffusion essentially restricts the time integration to $t\lesssim|k|^{-2/3}$.
\item \emph{Maxwellian case:} In the specific case of a spatially homogeneous Maxwellian mean-field solution $f_t=M_{\beta_t}$, a cancellation occurs and the condition~\eqref{eq:Sts-L2-ass} can be shown to hold whenever $K=-\nabla V\in L^1(\T^d)$ for some even potential $V\in L^2(\T^d)$, hence allowing for $K\in H^{-1}(\T^d)$.
To see this, indeed note that
\[\Sym(K_{f_t})(z_1,z_2)=\tfrac{\beta_t}2(v_1-v_2)\cdot\nabla V(x_1-x_2)=\tfrac{\beta_t}2(L_{f_t,1}+L_{f_t,2})\big(V(x_1-x_2)\big),\]
so that we can recognize a time-derivative
\[U_{t,r}^{\otimes2}\Sym(K_{f_r})=\tfrac{\beta_r}2\partial_rU_{t,r}^{\otimes2}\big(V(x_1-x_2)\big).\]
In particular, in the deterministic case $\alpha=0$, with $\beta_t\equiv\beta$, the time average reads
\[\Sym(P_{t,s})(z_1,z_2)=\tfrac\beta2\Big(V(x_1-x_2)-V\big(x_1-x_2-(t-s)(v_1-v_2)\big)\Big).\]
\end{enumerate}
\end{rem}
\bigskip

\section{Approximate Liouville flow method}\label{sec:approx-flow}
The starting point of our approximate-flow method is the formula of Lemma~\ref{lem:H-explicit} for the flow of the limiting Gaussian Liouville equation~\eqref{eq:Gauss-Liouv}: for $t\in[0,t_0]$, in case of initial data $H_\circ=1$, we have
\begin{equation}\label{eq:expand-H(t)}
H(t)=\exp^\diamond(-I_2(S_t))=\sum_{r\ge0}\frac{(-1)^r}{r!}I_{2r}(S_t^{\otimes r}),
\end{equation}
where the series converges in $L^2(\Omega_t)$.
This motivates the following strategy: we construct the finite-$N$ analogue of this explicit series for $H(t)$, view it as an approximate solution of~\eqref{eq:exactHN-pde}, and then appeal to a PDE estimate to compare it with the true finite-$N$ solution~$H_N$. More precisely, the finite-$N$ analogue of~\eqref{eq:expand-H(t)} reads
\begin{equation*}
M_N[S_t]:=\sum_{r=0}^{\lfloor N/2\rfloor}\frac{(-1)^r}{r!}I_{2r,N}(S_t^{\otimes r}),\qquad I_{2r,N}(S_t^{\otimes r})=\frac1{N^r}\sum_{i_1\ldots i_{2r}}^{\ne}\prod_{a=1}^rS_t(z_{i_{2a-1}},z_{i_{2a}}).
\end{equation*}
For later purposes, it is convenient to reformulate this through a sum over matchings:
\begin{equation}\label{eq:def-HN0}
M_N[S_t]=\sum_{M\in \Mcal_N}(-\tfrac2N)^{\sharp M}\prod_{\{i,j\}\in M}S_t(z_i,z_j),
\end{equation}
where $\Mcal_N$ stands for the set of matchings on subsets of $[N]$,
\[\Mcal_N=\Big\{\big\{\{i_1,i_2\},\ldots,\{i_{2r-1},i_{2r}\}\big\}:r\ge0,~i_1,\ldots,i_{2r}\in[N]~\text{all distinct}\Big\}.\]
Combining this with an approximation argument for the kernel $S_t$, we reduce the proof of Theorem~\ref{th:main} to some integrability and approximation questions for $S_t$, which will be addressed in the next section.
The approximation gives a little more freedom and will be convenient to absorb regular terms, but we emphasize that it will not help tackle the singularity of $K$ since in item~(ii) the defect needs to be controlled in $L^1_tL^2(f^{\otimes2})$.

\begin{prop}\label{prop:red-main}
Let $\alpha\ge0$ and $K\in L^r\cap H^{-1/2}(\T^d)$ for some $\tfrac43\le r\le2$.
Let $F_N\in C_w(\R^+;\Pc\cap L^\infty(\Dd^N))$ be a renormalized solution of the Liouville equation~\eqref{eq:Liouville} with chaotic initial data $F_N^\circ=f_\circ^{\otimes N}$, and let the Vlasov solution $f$ satisfy~\eqref{eq:ass-f}.
Assume that we can construct approximate kernels~$S^\delta$ on~$[0,T_0]$, for~$\delta>0$, such that:
\begin{enumerate}[(i)]
\item \emph{Symmetry and cancellations:} $S_0^\delta=0$, $S_t^\delta(z,z')=S^\delta_t(z',z)$, and $\int_\Dd S_t^\delta(z,z')f_t(z')dz'=0$;
\item \emph{Approximate equation:} the approximate kernels $S^\delta$ satisfy the same equation as $S$ with a defect that tends to $0$ in $L^1(0,T_0;L^2(f^{\otimes2}))$ as $\delta\downarrow0$, that is,
\[\eta_\delta:=\int_0^{T_0}\Big\|\Big(\partial_t+\sum_{i=1}^2(L_{f,i}+A_{f,i})\Big)S^\delta-\Sym(K_f)\Big\|_{L^2(f^{\otimes2})}\to0;\]
\item \emph{Regularity for fixed $\delta$:} for each fixed $\delta$ we have
\begin{gather*}
\nabla_{v_1}S^\delta\in L^1(0,T_0;L^q(f^{\otimes2}))\quad\text{with $q:=\tfrac{2r}{2r-1}\vee\tfrac{r}{2(r-1)}$;}\\
\bar K(x_1,x_2)\cdot\nabla_{f,v_1}S^\delta(z_1,z_2)\,\in L^1(0,T_0;L^1(f^{\otimes2})).
\end{gather*}
\end{enumerate}
Then there is some short time $t_0\in(0,T_0]$ such that
\[\sup_{0\le t\le t_0}\|H_N(t)-M_N[S_t]\|_{L^1(f_t^{\otimes N})}\to0\quad\text{as $N\uparrow\infty$}.\]
In particular, for all $t\in[0,t_0]$,
\[(H_N(t),W_{N,t})\Rightarrow (H(t),W_t)\qquad\text{under $f_t^{\otimes N}$}.\]
\end{prop}

\begin{proof}
We split the proof into five steps.

\medskip\noindent
{\bf Step~1:} Error estimate for the approximate finite-$N$ flow.\\
Given a smooth test function $\tilde H_N$, applying the Liouville operator to $\tilde H_Nf^{\otimes N}$, comparing with the Liouville equation~\eqref{eq:Liouville} for $F_N$, and using its renormalization property, we may estimate
\[\frac{d}{dt}\int_{\Dd^N}|H_N-\tilde H_N|f^{\otimes N}\le\int_{\Dd^N}|R_N\tilde H_N|f^{\otimes N},\]
where $R_N\tilde H_N$ is the defect for $\tilde H_N$ in the equation,
\begin{equation}\label{eq:def-RN}
R_N\tilde H_N:=\partial_t\tilde H_N+\sum_{i=1}^NL_{f,i}\tilde H_N+\frac1{N-1}\sum_{j\ne l}\bar K(x_j,x_l)\cdot\nabla_{f,v_j}\tilde H_N.
\end{equation}
Hence, provided $\tilde H_N(0)=H_N^\circ=1$,
\begin{equation}\label{eq:error-HtildeH}
\int_{\Dd^N}|H_N(t)-\tilde H_N(t)|\,f(t)^{\otimes N}\le\int_0^t\int_{\Dd^N}|R_N\tilde H_N|\,f^{\otimes N}.
\end{equation}
It remains to construct a suitable explicit $\tilde H_N$ that is controlled in the limit $N\uparrow\infty$ and such that the defect~$R_N\tilde H_N$ is small in $L^1(f^{\otimes N})$.

\medskip\noindent
{\bf Step~2:} Construction of the approximate solution.\\
As motivated above, we choose an approximate solution $\tilde H_N$ of the form~\eqref{eq:def-HN0}. More precisely, using the sequence of approximations $\{S_t^\delta\}_\delta$ of $S_t$, we choose
\[\tilde H_{N,\delta}(t):=M_N[S_t^\delta].\]
By definition, note that $\tilde H_{N,\delta}(0)=1$.
Denoting by $E^\delta$ the defect in the equation for $S^\delta$,
\begin{equation}\label{eq:err-SE}
E^\delta:=\Big(\partial_t+\sum_{i=1}^2(L_{f,i}+A_{f,i})\Big)S^\delta-\Sym(K_f),
\end{equation}
Duhamel's formula yields $S^\delta_t-S_t=\int_0^tB_{t,s}^{\otimes2}E^\delta_sds$, and assumption~(ii) then gives
\[\sup_{0\le t\le T_0}\|S^\delta_t-S_t\|_{L^2(f_t^{\otimes2})}\le e^{CT_0}\int_0^{T_0}\|E^\delta_s\|_{L^2(f_s^{\otimes2})}ds=e^{CT_0}\eta_\delta\to0.\]
As a consequence, by Proposition~\ref{prop:S-L2}, we may then choose $t_0\in(0,T_0]$ and $\delta_0>0$ such that
\begin{equation}\label{eq:bnd-S-1/2}
\sup_{0\le t\le t_0}\sup_{\delta\le\delta_0}\|S_t^\delta\|_{L^2(f_t^{\otimes2})}<\tfrac12.
\end{equation}
This bound ensures that the series for $\tilde H_{N,\delta}$ converges in $L^2(f^{\otimes N})$, uniformly in $N,\delta,t$: by definition~\eqref{eq:def-HN0}, using the orthogonality of Hoeffding components and the bound $\binom N{2r}(2r)!\le N^{2r}$, we indeed find
\begin{equation*}
 \|\tilde H_{N,\delta}\|_{L^2(f^{\otimes N})}^2
 \le \sum_{r\ge0}\frac{(2r)!}{r!^2}\|S^\delta\|_{L^2(f^{\otimes2})}^{2r}
 =\big(1-4\|S^\delta\|_{L^2(f^{\otimes2})}^2\big)^{-\frac12},
\end{equation*}
so that the above yields
\[\sup_{0\le t\le t_0}\sup_{\delta\le\delta_0}\|\tilde H_{N,\delta}\|_{L^2(f^{\otimes N})}^2\lesssim1.\]
In addition, telescoping the difference of the two tensor powers $(S^\delta)^{\otimes r}-S^{\otimes r}$, we similarly get, uniformly for $0\le t\le t_0$ and $N\ge1$,
\[\|\tilde H_{N,\delta}-M_N[S]\|_{L^2(f^{\otimes N})}^2\le\sum_{r\ge0}\frac{(2r)!}{r!^2}\|(S^\delta)^{\otimes r}-S^{\otimes r}\|_{L^2(f^{\otimes2r})}^2\lesssim\|S^\delta-S\|_{L^2(f^{\otimes2})}^2\lesssim\eta_\delta^2\to0.\]
On the other hand, by the convergence of the Hoeffding series, comparing with the Wiener chaos expansion~\eqref{eq:expand-H(t)} for the limit flow, we have for $t\le t_0$,
\begin{equation*}
(M_N[S_t],W_{N,t})\Rightarrow (H(t),W_t)\qquad\text{under $f_t^{\otimes N}$}.
\end{equation*}
Combining these estimates with~\eqref{eq:error-HtildeH}, we deduce that the conclusion follows if we can prove, for every fixed~$0<\delta\le\delta_0$,
\begin{equation}\label{eq:todo-remainder}
 \limsup_{N\uparrow\infty}\int_0^{t_0}\!\int_{\Dd^N}
       |R_N\tilde H_{N,\delta}|f^{\otimes N}
 \lesssim\eta_\delta.
\end{equation}
This is the purpose of the remaining three steps.

\medskip\noindent
{\bf Step~3:} Explicit calculation of the defect $R_N\tilde H_{N,\delta}$.\\
Henceforth, we let $0<\delta\le\delta_0$ be fixed, and we drop it from the notation, abbreviating $S=S^\delta$, $\tilde H_N=\tilde H_{N,\delta}$, etc.
In order to formulate an equation for $\tilde H_N=M_N[S]$, we introduce some notation:
\begin{enumerate}[---]
\item for an index subset $I\subset[N]$, we similarly define $\tilde H_I=M_I[S]$ as the sum~\eqref{eq:def-HN0} restricted to the set~$\Mcal_I$ of matchings on subsets of $I$, namely
\[\tilde H_I=M_I[S]=\sum_{M\in\Mcal_I}(-\tfrac2N)^{\sharp M}\prod_{\{i,j\}\in M}S(z_i,z_j);\]
\smallskip\item for $1\le j\le N$ and a kernel $h_j$ on $\Dd^j$,
\[\Ccal_N^j[h_j]\tilde H_N:=\sum_{i_1\ldots i_j}^{\ne}h_j(z_{i_1},\ldots,z_{i_j})\tilde H_{[N]\setminus\{i_1,\ldots,i_j\}}.\]
\end{enumerate}
In these terms, applying the mean-field transport operator to $\tilde H_N$, noting that distinct matched pairs involve disjoint variables, and using~\eqref{eq:err-SE}, we obtain
\begin{equation}\label{eq:decomp-Liouv(tildeHN)}
\Big(\partial_t+\sum_{i=1}^NL_{f,i}\Big)\tilde H_N
=-\tfrac1N\Ccal_N^2[E]\tilde H_N-\tfrac1N\Ccal_N^2[K_f]\tilde H_N+\tfrac2N\Ccal_N^2[A_{f,1}S]\tilde H_N.
\end{equation}
This gives the first part of $R_N\tilde H_N$, and it remains to express the last term in~\eqref{eq:def-RN}.
To this aim, note that, for $i\in I\subset[N]$, distinguishing whether $i$ is paired or not, we can decompose
\begin{equation}\label{eq:flow-split}
\tilde H_I=\tilde H_{I\setminus\{i\}}-\tfrac2N\sum_{k\in I\setminus\{i\}}S(z_i,z_k)\tilde H_{I\setminus\{i,k\}} .
\end{equation}
In particular,
\[\nabla_{f,v_j}\tilde H_N
=(\nabla_v\log f)(z_j)\,\tilde H_{[N]\setminus\{j\}}-\tfrac2N\sum_{k:k\ne j}^N(\nabla_{f,v_j}S)(z_j,z_k)\,\tilde H_{[N]\setminus\{j,k\}}.\]
Further using~\eqref{eq:flow-split} to split at another index $l$, and separating the case $k=l$ in the sum, we obtain for the second term in~\eqref{eq:def-RN},
\begin{multline*}
\frac1{N-1}\sum_{j\ne l}\bar K(x_j,x_l)\cdot\nabla_{f,v_j}\tilde H_N
=\tfrac1{N-1}\Ccal_N^2[K_f]\tilde H_N
-\tfrac2{N(N-1)}\Ccal_N^3\Big[K_f(z_2,z_1)S(z_1,z_3)\Big]\tilde H_N\\[-3mm]
-\tfrac2{N(N-1)}\Ccal_N^2\Big[\bar K(x_1,x_2)\cdot \nabla_{f,v_1}S(z_1,z_2)\Big]\tilde H_N\\
-\tfrac2{N(N-1)}\Ccal_N^3\Big[\bar K(x_1,x_2)\cdot \nabla_{f,v_1}S(z_1,z_3)\Big]\tilde H_N\\
+\tfrac4{N^2(N-1)}\Ccal_N^4\Big[\bar K(x_1,x_2)\cdot \nabla_{f,v_1}S(z_1,z_3)S(z_2,z_4)\Big]\tilde H_N.
\end{multline*}
Combining this with~\eqref{eq:decomp-Liouv(tildeHN)} into the definition~\eqref{eq:def-RN} of the defect, we get after simplifications
\begin{multline}\label{eq:RNHN-v0}
R_N\tilde H_N=-\tfrac1N\Ccal_N^2[E]\tilde H_N+\tfrac1{N(N-1)}\Ccal_N^2[K_f]\tilde H_N+\tfrac2N\Ccal_N^2[A_{f,1}S]\tilde H_N\\
-\tfrac2{N(N-1)}\Big(\Ccal_N^2[Q_2]\tilde H_N+\Ccal_N^3[Q_3]\tilde H_N\Big)+\tfrac4{N^2(N-1)}\Ccal_N^4[Q_4]\tilde H_N,
\end{multline}
in terms of the kernels
\begin{eqnarray*}
Q_2&:=&\bar K(x_1,x_2)\cdot\nabla_{f,v_1}S(z_1,z_2),\\
Q_3&:=&\bar K(x_1,x_2)\cdot\nabla_{f,v_1}S(z_1,z_3)+K_f(z_2,z_1)S(z_1,z_3),\\
Q_4&:=&\bar K(x_1,x_2)\cdot\nabla_{f,v_1}S(z_1,z_3)S(z_2,z_4).
\end{eqnarray*}
Note that these kernels are $f$-centered in each variable, except for $Q_2$ in~$z_2$, $Q_3$ in~$z_1$, and $Q_4$ in~$z_2$. This will not be problematic for our estimates on $Q_2$ and $Q_4$, but we need to correct it for $Q_3$: explicitly, we shall subtract the centering
\[\int_\Dd Q_3(z_1,z_2,z_3)\,f(z_1)\,dz_1=(A_{f,1}S)(z_2,z_3).\]
For the contribution of this average in the expression for $\Ccal_N^3[Q_3]$, since it only depends on two variables, we obtain the following identity by summing formula~\eqref{eq:flow-split} over the possible choices of the third index:
\[\Ccal_N^3\big[(A_{f,1}S)(z_2,z_3)\big]=(N-2)\Ccal_N^2[A_{f,1}S]+\tfrac2N\Ccal_N^4\Big[S(z_1,z_4)(A_{f,1}S)(z_2,z_3)\Big].\]
Inserting this into~\eqref{eq:RNHN-v0}, we obtain
\begin{equation}\label{eq:decomp-RNHN}
 R_N\tilde H_N=-\tfrac1N\Ccal_N^2[E]\tilde H_N-\tfrac2{N(N-1)}\Big(\Ccal_N^2[T_2]\tilde H_N+\Ccal_N^3[T_3]\tilde H_N\Big)+\tfrac4{N^2(N-1)}\Ccal_N^4[T_4]\tilde H_N,
\end{equation}
in terms of
\begin{eqnarray*}
T_2&=&Q_2-A_{f,1}S-\tfrac12 K_f,\\
T_3&=&Q_3-(A_{f,1}S)(z_2,z_3),\\
T_4&=&Q_4-S(z_1,z_4) (A_{f,1}S)(z_2,z_3).
\end{eqnarray*}
Note that these kernels are now $f$-centered except for $T_2$ and $T_4$ in $z_2$. Also note that $E$ is centered in both variables, using
\[\int_{\Dd}(A_fh)f=0,\qquad\int_\Dd(\partial_th+L_fh)f=\frac{d}{dt}\int_\Dd hf.\]

\medskip\noindent
{\bf Step~4:} Estimates on $\Ccal_N^j[h]$.\\
For a kernel $h$ on $\Dd^j$ that is $f$-centered in each of its last $\ell$ variables, we claim that, for all $0\le t\le t_0$ and $1\le p_1\le\ldots \le p_\ell\le2$,
\begin{equation}\label{eq:est-CNj-L1}
\|\Ccal_N^j[h]\tilde H_N\|_{L^1(f^{\otimes N})}\lesssim_jN^{j-\ell+\sigma}\|h\|_{L^1(f^{\otimes j-\ell};L^{p_1}\ldots L^{p_\ell}(f^{\otimes \ell}))},\qquad\sigma:=\tfrac1{p_1}+\ldots+\tfrac1{p_\ell}.
\end{equation}
To prove this estimate, let us first consider the case $\ell=j$, that is, the case of a kernel $h$ on $\Dd^j$ that is~$f$-centered in every variable. By definition of $\Ccal_N^j$ and of $\tilde H_N$, the series takes the form
\[\Ccal_N^j[h]\tilde H_N=\sum_{r\ge0}\frac{(-1)^r}{N^rr!}\sum_{i_1,\ldots, i_{2r+j}}^{\ne}(h\otimes S^{\otimes r})(z_{i_1},\ldots,z_{i_{2r+j}}),\]
and thus, taking the $L^2(f^{\otimes N})$ norm and using the orthogonality ensured by the $f$-centering of $h$ in each variable,
\[\|\Ccal_N^j[h]\tilde H_N\|_{L^2(f^{\otimes N})}^2\le N^j\|h\|_{L^2(f^{\otimes j})}^2\sum_{r\ge0}\frac{(2r+j)!}{r!^2}\|S\|_{L^2(f^{\otimes2})}^{2r},\]
hence, using~\eqref{eq:bnd-S-1/2}, for $0\le t\le t_0$,
\begin{equation}\label{eq:bnd-CNjL2}
\|\Ccal_N^j[h]\tilde H_N\|_{L^2(f^{\otimes N})}^2\lesssim_j N^j \|h\|_{L^2(f^{\otimes j})}^2.
\end{equation}
This proves the claim~\eqref{eq:est-CNj-L1} in case $\ell=j$ with $p_1=\ldots=p_j=2$.
From this, we can deduce the general case by interpolation. Indeed, given a kernel $h$ on $\Dd^j$ that is only $f$-centered in each of its last~$\ell$ variables, we can decompose it as follows, for any $0\le k\le\ell$,
\[\Ccal_N^j[h]\tilde H_N=\sum_{i_1,\ldots,i_{j-k}}^{\ne}\Ccal_{[N]\setminus\{i_1,\ldots,i_{j-k}\}}^{k}\big[h(z_{i_1},\ldots,z_{i_{j-k}},\cdot)\big]\,\tilde H_{[N]\setminus\{i_1,\ldots,i_{j-k}\}},\]
and thus, by~\eqref{eq:bnd-CNjL2} and Jensen's inequality,
\[\|\Ccal_N^j[h]\tilde H_N\|_{L^1(f^{\otimes N})}\lesssim_j N^{j-\frac k2}\|h\|_{L^1(f^{\otimes j-k};L^2(f^{\otimes k}))}.\]
For any $1\le p_1\le\ldots\le p_\ell\le2$, since $(1/p_1,\ldots,1/p_\ell)$ can be written as a convex combination of vectors with $k$ entries equal to $1$ followed by $\ell-k$ entries equal to $1/2$, the claim~\eqref{eq:est-CNj-L1} follows by interpolation.

Moreover, we show the following borderline improvement of~\eqref{eq:est-CNj-L1}: for a kernel~$h$ on $\Dd^j$ that is $f$-centered in each of its last $\ell$ variables and that belongs to $L^1(0,t_0;L^1(f^{\otimes j-\ell};L^{p_1}\ldots L^{p_\ell}(f^{\otimes \ell})))$ for some $1\le p_1\le\ldots\le p_\ell\le2$ with $\sigma:=\tfrac1{p_1}+\ldots+\tfrac1{p_\ell}>\frac\ell2$, we have
\begin{equation}\label{eq:est-CNj-L1+}
N^{-(j-\ell+\sigma)}\int_0^{t_0}\|\Ccal_N^j[h]\tilde H_N\|_{L^1(f^{\otimes N})}\to0.
\end{equation}
This follows from an approximation argument: choosing an approximate sequence of bounded kernels~$(h_\e)_\e$ with the same $f$-cancellations as $h$, such that $h_\e\to h$ in $L^1(0,t_0;L^1(f^{\otimes j-\ell};L^{p_1}\ldots L^{p_\ell}(f^{\otimes \ell})))$, we can decompose $h=h_\e+(h-h_\e)$ and appeal to~\eqref{eq:est-CNj-L1} to the effect of
\[N^{-(j-\ell+\sigma)}\|\Ccal_N^j[h]\tilde H_N\|_{L^1(f^{\otimes N})}\lesssim_j N^{\frac \ell2-\sigma}\|h_\e\|_{L^2(f^{\otimes N})}+\|h-h_\e\|_{L^1(f^{\otimes j-\ell};L^{p_1}\ldots L^{p_\ell}(f^{\otimes \ell}))}.\]
Taking the time integral and using the condition $\sigma>\frac\ell2$, the first term tends to $0$ as $N\uparrow\infty$ for fixed~$\e$, while the second term tends to $0$ as $\e\downarrow0$, thus proving~\eqref{eq:est-CNj-L1+}.

\medskip\noindent
{\bf Step~5:} Conclusion and proof of~\eqref{eq:todo-remainder}.\\
We consider separately the different terms in the reformulation~\eqref{eq:decomp-RNHN} of the defect $R_N\tilde H_N$. For the first term, by~\eqref{eq:bnd-CNjL2} and by the assumption on $E$, we find
\[\frac1N\int_0^{t_0}\|\Ccal_N^2[E]\tilde H_N\|_{L^1(f^{\otimes N})}\lesssim\int_0^{t_0}\|E\|_{L^2(f^{\otimes2})}\le\eta_\delta.\]
For the second term in~\eqref{eq:decomp-RNHN}, we note that the assumption~(iii) in the statement yields $Q_2\in L^1(0,t_0;L^1(f^{\otimes2}))$, that the assumptions on $K,f$ and Proposition~\ref{prop:S-L2} ensure $A_{f,1}S\in L^\infty(0,t_0;L^2(f^{\otimes2}))$ and $K_f\in L^\infty(0,t_0;L^1(f^{\otimes2}))$, hence $T_2\in L^1(0,t_0;L^1(f^{\otimes2}))$. By~\eqref{eq:est-CNj-L1+}, recalling that $T_2$ is $f$-centered only in $z_1$, this entails
\[\frac1{N^2}\int_0^{t_0}\|\Ccal_N^2[T_2]\tilde H_N\|_{L^1(f^{\otimes N})}\to0.\]
We turn to the third term in~\eqref{eq:decomp-RNHN}. Given the choice of $r,q$ in assumption~(iii), let $p:=r\wedge q$, which satisfies
\[\frac1p+\frac1r+\frac1q=2,\qquad p\le\tfrac32,\qquad q\le2,\]
and consider the mixed space
\[X_3:=\left\{\begin{array}{lll}
 L_1^pL_2^rL_3^q&:&r\le q,\\
 L_1^pL_3^qL_2^r&:&q\le r,
 \end{array}\right.\]
with the shorthand notation $L^p_j=L^p(f(z_j)dz_j)$. Recalling $K\in L^r(\T^d)$ and the assumptions on $f$, we get by definition of $Q_3$,
\begin{eqnarray*}
\|Q_3\|_{X_3}
&\le&\big(\|K\|_{L^r}+\|K\ast f\|_{L^\infty}\big)\Big(\|\nabla_{v_1}S\|_{L^p(f;L^q(f))}+\|\nabla_{v}\log f\|_{L^{\frac{2p}{2-p}}(f)}\|S\|_{L^2(f;L^q(f))}\Big)\\[-1mm]
&&+~\|K\|_{L^r}\|\nabla_v\log f\|_{L^\infty_xL^r_v(f)}\|S\|_{L^p(f;L^q(f))}\\
&\lesssim&\|\nabla_{v_1}S\|_{L^p(f;L^q(f))}+\|S\|_{L^2(f^{\otimes2})}.
\end{eqnarray*}
By assumption~(iii) and Proposition~\ref{prop:S-L2}, we deduce $Q_3\in L^1(0,t_0;X_3)$, hence also $T_3\in L^1(0,t_0;X_3)$. By~\eqref{eq:est-CNj-L1+}, recalling that $T_3$ is $f$-centered in each variable, we thus deduce
\[\frac1{N^2}\int_0^{t_0}\|\Ccal_N^3[T_3]\tilde H_N\|_{L^1(f^{\otimes N})}\to0.\]
It remains to examine the fourth term in~\eqref{eq:decomp-RNHN}. Given the choice of $r,q$ in assumption~(iii), let $1\le s\le p\le q\le2$ with
\[\frac1s=\frac1r+\frac1p-\frac12=\frac32-\frac1q,\]
and consider the mixed space
\[X_4:=L^1_2L^s_1L^q_3L^2_4.\]
Note that we start with $L^1$ norm in $z_2$ as $T_4$ is not $f$-centered in that variable. By definition of $Q_4$, we can estimate
\begin{eqnarray*}
\|Q_4\|_{X_4}&\le&\big\|\bar K(x_1,x_2)\|\nabla_{f,v_1}S(z_1,z_3)\|_{L^q_3}\big\|_{L^2_2L^s_1}\|S\|_{L^2(f^{\otimes2})}\\
&\lesssim&\Big(\||K|^s\ast g\|_{L^{2/s}(\T^d)}^{1/s}+\|g\|_{L^1(\T^d)}^{1/s}\Big)\|S\|_{L^2(f^{\otimes2})},
\end{eqnarray*}
in terms of
\[g(x_1):=\int_{\R^d}\|\nabla_{f,v_1}S(z_1,\cdot)\|_{L^q(f)}^s\,f(z_1)\,dv_1.\]
By Young's convolution inequality, with $K\in L^r(\T^d)$ and $\frac1s=\frac1r+\frac1p-\frac12$, we deduce
\[\|Q_4\|_{X_4}\lesssim \|g\|_{L^{p/s}(\T^d)}^{1/s}\|S\|_{L^2(f^{\otimes2})}\lesssim\|\nabla_{f,v_1}S\|_{L^p(f;L^q(f))}\|S\|_{L^2(f^{\otimes2})}.\]
By assumption~(iii) and Proposition~\ref{prop:S-L2}, we deduce $Q_4\in L^1(0,t_0;X_4)$, hence also $T_4\in L^1(0,t_0;X_4)$. By~\eqref{eq:est-CNj-L1+} with $\frac 1s+\frac1q+\frac12=2$, recalling that $T_4$ is $f$-centered in each variable except $z_2$, we thus deduce
\[\frac1{N^3}\int_0^{t_0}\|\Ccal_N^4[T_4]\tilde H_N\|_{L^1(f^{\otimes N})}\to0.\]
Combining these estimates for the four different terms of~\eqref{eq:decomp-RNHN}, we obtain~\eqref{eq:todo-remainder}, and the conclusion follows.
\end{proof}

\section{Dispersion estimates along characteristics}\label{sec:occ-det}

In the deterministic case $\alpha=0$, based on suitable dispersion estimates along kinetic characteristics, we show that the approximability/integrability requirements of Proposition~\ref{prop:red-main} are precisely satisfied under the assumptions of Theorem~\ref{th:main}, thus concluding the proof of the latter.

\begin{prop}\label{prop:occ-det}
Let $\alpha=0$, let the kernel $K$ be as in~\eqref{eq:ass-K0}, and let the Vlasov solution $f$ satisfy~\eqref{eq:ass-f}. Then, up to shortnening the time interval $[0,T_0]$, we can construct approximate kernels $S^\delta$ satisfying the requirements of Proposition~\ref{prop:red-main}.
\end{prop}

\subsection{Dispersion along characteristics}
We start by recalling the classical dispersion estimate for free transport on $\R^d\times\R^d$, going back to Bardos and Degond~\cite{Bardos-Degond-85},
\[\|g(x-tv,v)\|_{L^\infty_xL^1_v}\le t^{-d}\|g\|_{L^1_xL^\infty_v},\]
and we refer to Castella and Perthame~\cite{Castella-Perthame-96} for its extension to mixed $L^p$ spaces and the corresponding Strichartz estimates.
In the present context, we shall exploit the same dispersive mechanism to gain integrability when averaging a spatial function along characteristics: for $1\le p\le2$ and any interval~$I$ of length $|I|\le1$, we show that
\begin{equation}\label{eq:dispersion-along-char}
\Big\|\int_I|h(x-sv)|\,ds\Big\|_{L^p(M)}\lesssim |I|^{\frac1p}\|h\|_{L^{\frac{dp}{d+p-1}}(\T^d)},
\end{equation}
with respect to the Maxwellian distribution $M(dz)\propto e^{-|v|^2/2}dz$ on $\Dd$.
To understand the connection with dispersion, consider the case $p=2$ and expand the square on the left-hand side. This leads us to consider the values of $h$ along the same characteristic at two different times. The same change of variables underlying the above dispersion estimate then yields, for all $s\in\R$ and $\tau>0$,
\begin{equation}\label{eq:dispersion-along-char-2}
\int_{\Dd} h(x-sv)\,h(x-(s+\tau)v)\,\gamma(dz)=\int_{\T^d}h(y)\,(\mathfrak G_\tau\ast h)(y)\,dy,
\end{equation}
in terms of the periodized Gaussian
\[\mathfrak G_\tau(y):=(2\pi\tau^2)^{-\frac d2}\sum_{n\in\Z^d}\exp\Big(-\frac{|y+n|^2}{2\tau^2}\Big).\]
Integrating this Gaussian kernel with respect to the time difference $\tau$ leads to a Riesz potential of order one, and the claimed estimate~\eqref{eq:dispersion-along-char} for $p=2$ then follows from the Hardy-Littlewood-Sobolev inequality. The general case $1\le p\le 2$ is deduced by interpolation with the trivial bound for $p=1$.

We extend this argument to the kinetic characteristics associated to the Vlasov equation. More precisely, for $s,t\in[0,T_0]$, let
$Z_{s,t}(z)=(X_{s,t}(z),V_{s,t}(z))$ denote the characteristic
\begin{equation}\label{eq:kin-char}
\partial_s X_{s,t}=V_{s,t},\qquad \partial_s V_{s,t}=(K\ast f_s)(X_{s,t}),\qquad Z_{t,t}(z)=z.
\end{equation}
Given a fixed time $t\in[0,T_0]$, consider the relative position of two independent such characteristics,
\[Y_s:=X_{s,t}(z_1)-X_{s,t}(z_2).\]
The following result extends both~\eqref{eq:dispersion-along-char} and a bilinear version of~\eqref{eq:dispersion-along-char-2} in this setting.

\begin{lem}[Dispersion estimates]\label{lem:dispers}
Let $\alpha=0$, $K\in L^1(\T^d)$, and let the Vlasov solution $f$ satisfy~\eqref{eq:ass-f}. There exists some $\tau_0\in(0,1\wedge T_0]$ such that the following estimates hold uniformly in $t\in[0,T_0]$.
\begin{enumerate}[(i)]
\item For $0\le s<s+\tau\le T_0$ with $\tau\le\tau_0$ and any nonnegative functions $g,h$ on $\T^d$,
\begin{equation}\label{eq:occ-two}
\int_{\Dd^2}g(Y_s)\,h(Y_{s+\tau})\,f_t^{\otimes2}
\lesssim\int_{\T^d}g(y)\,(\mathfrak G_{C\tau}*h)(y)\,dy.
\end{equation}
\item For any interval $I\subset[0,T_0]$ with $|I|\le\tau_0$, any $1\le p\le2$, and any function $h$ on $\T^d$,
\begin{equation}\label{eq:occ-int}
\Big\|\int_I |h(Y_s)|\,ds\Big\|_{L^p(f_t^{\otimes2})}
\lesssim |I|^{\frac1p}\|h\|_{L^{\frac{dp}{d+p-1}}(\T^d)}.
\end{equation}
\end{enumerate}
\end{lem}

To illustrate the meaning of this estimate, take $h=\mathds1_{B_\ell}$ in~(ii): this leads to the following estimate on the time spent by two characteristics at distance less than $\ell$ from one another,
\[\int_{\Dd^2}\Big(\int_I\mathds1_{|Y_s|<\ell}\,ds\Big)^pf_t^{\otimes2}\lesssim |I|\ell^{d+p-1},\qquad 1\le p\le2.\]
This is consistent with the elementary observation that two particles with $O(1)$ relative velocity typically spend a time of order $\ell$ at such distances: the particles have a probability $O(|I|\ell^{d-1})$ of coming within distance $\ell$ of one another during the time interval $I$, which is multiplied by the duration $O(\ell)$ to the power $p$. The estimate shows that this scaling persists after averaging over all relative velocities.

\begin{proof}[Proof of Lemma~\ref{lem:dispers}]
We split the proof into two steps.

\medskip\noindent
\textbf{Step~1:} Two-time dispersion estimate~(i).\\
Since $f$ satisfies the Vlasov equation, we have $(Z_{s,t})_*f_t=f_s$, and thus
\[\int_{\Dd^2}g(Y_s)\,h(Y_{s+\tau})\,f_t^{\otimes2}=\int_{\Dd^2}g(x-x')\,h(X_{s+\tau,s}(z)-X_{s+\tau,s}(z'))\,f_s(z)f_s(z')\,dzdz'.\]
By the assumed regularity of $K\ast f$, cf.~\eqref{eq:ass-f}, integrating the characteristic equation yields
\[|X_{s+\tau,s}(z)-x-\tau v|\lesssim\tau^2,\qquad|\nabla_vX_{s+\tau,s}(z)-\tau\Id|\lesssim\tau^3.\]
For $\tau_0$ small enough, $v\mapsto\tau^{-1}X_{s+\tau,s}(x,v)-v$ is therefore a contraction, and the map $X_{s+\tau,s}(x,\cdot)$ is a global diffeomorphism of $\R^d$ with $|\!\Det\nabla_vX_{s+\tau,s}|\gtrsim \tau^d$. Changing variables to $y=X_{s+\tau,s}(x,v)$, the Maxwellian bound for $f$ in~\eqref{eq:ass-f} becomes
\[f_s(x,v)\,dv\lesssim e^{-c|v|^2}\,dv\lesssim \tau^{-d}e^{-c'|y-x|^2/\tau^2}\,dy.\]
Applying this bound in both velocities, estimating the convolution and using periodicity of $h$ yields~(i).

\medskip\noindent
\textbf{Step~2:} $L^p$ dispersion estimate~(ii).\\
For $p=1$, the result~(ii) is trivial. By interpolation, it suffices to prove it for $p=2$. Expanding the square, using~(i), we find
\begin{eqnarray*}
\Big\|\int_I|h(Y_s)|\,ds\Big\|_{L^2(f_t^{\otimes2})}^2
&=&\int_I\int_{I-s}\Big(\int_{\Dd^2}|h(Y_s)||h(Y_{s+\tau})|\,f_t^{\otimes2}\Big)d\tau ds\\
&\lesssim&|I|\int_0^{\tau_0}\Big(\int_{\T^d}|h(y)|\,(\mathfrak G_{C\tau}\ast |h|)(y)\,dy\Big)d\tau.
\end{eqnarray*}
For $d\ge2$, the time integral of the Gaussian kernel is bounded by a (periodic) Riesz potential of order~$1$,
\begin{equation}\label{eq:int-GCt}
\int_0^{\tau_0}\mathfrak G_{C\tau}(y)\,d\tau
\lesssim 1+\int_0^1\tau^{-d}e^{-c\tau^{-2}|y|_{\T^d}^2}\,d\tau
\lesssim I_1(y):=1+|y|^{1-d}_{\T^d}.
\end{equation}
The Hardy-Littlewood-Sobolev inequality then gives
\begin{eqnarray*}
\Big\|\int_I|h(Y_s)|\,ds\Big\|_{L^2(f_t^{\otimes2})}^2
\lesssim|I|\int_{\T^d}|h|(I_1\ast |h|)\lesssim|I|\|h\|_{L^{2d/(d+1)}(\T^d)}^2,
\end{eqnarray*}
which concludes the proof.
\end{proof}

\subsection{Proof of Proposition~\ref{prop:occ-det}}
We start with the case $d\ge6$, which allows for a straightforward construction, and we then turn to the more delicate cases $3\le d\le5$ and $d=2$.

\subsubsection{High-dimensional case $d\ge6$.}
By Duhamel's formula, in terms of the mean-field transport propagator $U_{t,s}$, we can decompose
\[S_t=\int_0^tU_{t,s}^{\otimes2}\Sym(K_{f_s})\,ds-\int_0^tU_{t,s}^{\otimes2}(A_{f_s,1}+A_{f_s,2})S_s\,ds.\]
The first term is the singular one, as $\Sym(K_f)$ need not belong to $L^2(f^{\otimes2})$ under our assumptions, while in the second term the source $(A_{f,1}+A_{f,2})S$ does belong to $L^\infty_tL^2(f^{\otimes2})$ by the boundedness of~$A_f$ and by Proposition~\ref{prop:S-L2}. As a consequence, the second term can simply be dropped through the approximation allowed in Proposition~\ref{prop:red-main}, so that we can focus on the first term.
More precisely, for~$\delta>0$, let us approximate the source $R:=(A_{f,1}+A_{f,2})S$ by a smooth, symmetric, $f$-centered function $R^\delta$ with
\begin{equation}\label{eq:approx-Rdelta}
\int_0^{T_0}\|R^\delta-R\|_{L^2(f^{\otimes2})}\le\delta,
\end{equation}
and define the approximations
\begin{equation}\label{eq:defSdelta0}
S^\delta_t:=\int_0^tU_{t,s}^{\otimes2}\Sym(K_{f_s})\,ds-\int_0^tU_{t,s}^{\otimes2}R^\delta_sds.
\end{equation}
For this choice, the defect in the equation for $S$ reads
\begin{equation}\label{eq:comput-Edelta}
E^\delta:=\Big(\partial_t+\sum_{i=1}^2(L_{f,i}+A_{f,i})\Big)S^\delta-\Sym(K_f)=(A_{f,1}+A_{f,2})(S^\delta-S)-(R^\delta-R),
\end{equation}
hence, by the choice~\eqref{eq:approx-Rdelta} of $R^\delta$ and by the boundedness of $A_f$ and $U_{t,s}$, we find
\[\int_0^{T_0}\|E^\delta\|_{L^2(f^{\otimes2})}\lesssim\delta+\int_0^{T_0}\|S^\delta-S\|_{L^2(f^{\otimes2})}\lesssim\delta.\]
It remains to check the regularity requirement~(iii) of Proposition~\ref{prop:red-main}. Since $R^\delta$ is smooth and since~$f$ satisfies~\eqref{eq:ass-f}, it suffices to check that the first term in~\eqref{eq:defSdelta0},
\begin{equation}\label{eq:tildeS}
P_t:=\int_0^tU_{t,s}^{\otimes2}\Sym(K_{f_s})\,ds,
\end{equation}
has the desired regularity. More precisely, as the assumptions ensure $K\in L^r(\T^d)$ for $r=\frac{2d}{d+1}$ by the Sobolev embedding, we need to check
\begin{gather}
\nabla_{v_1}P\in L^1(0,\tau_0;L^q(f^{\otimes2})),\qquad q:=\tfrac{2r}{2r-1}=\tfrac{4d}{3d-1},\label{eq:reg-P1}\\
\bar K\cdot\nabla_{f,v_1}P\,\in L^1(0,\tau_0;L^1(f^{\otimes2})).\label{eq:reg-P2}
\end{gather}

We start with the proof of~\eqref{eq:reg-P1}. In terms of the backward kinetic characteristics~\eqref{eq:kin-char}, we can represent $U_{t,s}h=h(Z_{s,t})$. Together with the assumptions~\eqref{eq:ass-f} on $f$, we may then estimate
\begin{equation}\label{eq:dec-nabP}
|\nabla_{v_1}P_t|\lesssim\langle v\rangle\int_0^t\Big(|K(Y_s)|+|\nabla_{v_1}Y_s||\nabla K(Y_s)|\Big)ds\lesssim\langle v\rangle\int_0^t\Big(|K(Y_s)|+(t-s)|\nabla K(Y_s)|\Big)ds,
\end{equation}
hence, by Lemma~\ref{lem:dispers}(ii), provided $t\le\tau_0$ and $1\le p\le2$,
\begin{equation*}
\|\nabla_{v_1}P\|_{L^p(f_t^{\otimes2})}
\lesssim t^{\frac1p}\Big(\|K\|_{L^{\frac{dp}{d+p-1}}(\T^d)}+t\|\nabla K\|_{L^{\frac{dp}{d+p-1}}(\T^d)}\Big).
\end{equation*}
The assumptions on $K$ yield $\nabla_{v_1}P\in L^{\frac{2(d-1)}{d+1}}(f^{\otimes2})$, which proves~\eqref{eq:reg-P1} for $d\ge6$ as $\frac{2(d-1)}{d+1}\ge\frac{4d}{3d-1}$.

We now turn to the proof of~\eqref{eq:reg-P2}. In terms of the backward kinetic characteristics~\eqref{eq:kin-char}, similarly as above, we can bound
\begin{equation}\label{eq:decomp-prodKP}
|\bar K\cdot\nabla_{f,v_1}P_t|\lesssim \langle v\rangle^2\big(|K(x_1-x_2)|+1\big)\int_0^t\big(|K(Y_s)|+(t-s)|\nabla K(Y_s)|\big)ds.
\end{equation}
and thus, by Lemma~\ref{lem:dispers}(i), for $t\le\tau_0$,
\[\|\bar K\cdot\nabla_{f,v_1}P_t\|_{L^1(f^{\otimes2})}\lesssim\int_0^t\int_{\T^d}(|K|+1)\big(\mathfrak G_{C\tau}\ast|K|+\tau\mathfrak G_{C\tau}\ast|\nabla K|\big)d\tau.\]
Using~\eqref{eq:int-GCt} and more generally
\begin{equation}\label{eq:int-GCt-bis}
\int_0^{\tau_0}\tau^{\alpha-1}\mathfrak G_{C\tau}(y)\,d\tau\lesssim I_\alpha(y):=1+|y|^{\alpha-d}_{\T^d},\qquad0<\alpha<d,
\end{equation}
we deduce
\[\|\bar K\cdot\nabla_{f,v_1}P_t\|_{L^1(f^{\otimes2})}\lesssim \int_{\T^d}(|K|+1)\big(I_1\ast|K|+I_2\ast|\nabla K|\big),\]
hence, by the Hardy-Littlewood-Sobolev inequality, for $d>3$,
\[\|\bar K\cdot\nabla_{f,v_1}P_t\|_{L^1(f^{\otimes2})}\lesssim \|K\|_{L^{2d/(d+1)}}\Big(\|K\|_{L^{2d/(d+1)}}+\|\nabla K\|_{L^{2d/(d+3)}}\Big).\]
This proves~\eqref{eq:reg-P2}, and the conclusion follows in the high-dimensional case $d\ge6$.\qed

\subsubsection{Low-dimensional case $3\le d\le5$}
We refine the above high-dimensional argument based on the following observation: in the velocity derivative estimate~\eqref{eq:dec-nabP}, the term involving $\nabla K$ appears with a prefactor proportional to the time lapse $|\nabla_{v_1}Y_s|\lesssim t-s$. If we could restrict the time integral so that $t-s$ is comparable to the spatial scale on which $\nabla K$ varies, then this could compensate for the lost gradient. On the other hand, truncating the time integral defining $P_t$ creates an additional defect in the equation for $S$. Modulating the time cut-off, this defect can itself be written as a time average along characteristics, so we can estimate it by dispersion. We choose the length of the cutoff by balancing the gain in the velocity derivative estimate and the $L^2$ cost for the additional defect.

More precisely, take a smooth dyadic decomposition $K=\sum_{j\ge0}K_j$, with $K_0$ the low-frequency part and $K_j$ localized at frequencies $|\xi|\simeq 2^j$ in Fourier space. For a parameter $\kappa>0$ to be chosen later on, we integrate the contribution of $K_j$ only on a small time window of size $2^{-\kappa j}$. We do this through a continuous cut-off: let $\chi_0\equiv1$, and for $j\ge1$ let $\chi_j(\tau)=1$ for $\tau\le2^{-\kappa(j+1)}$, let it decrease linearly to~$0$ on $I_j:=[2^{-\kappa(j+1)},2^{-\kappa j}]$, and let it vanish for $\tau\ge2^{-\kappa j}$. We then consider
\begin{equation}
S_t^\delta:=\tilde P_t-\int_0^t U_{t,s}^{\otimes2}R_s^\delta\,ds,\qquad \tilde P_t:=\sum_{j\ge0}\int_0^t\chi_j(t-s)\,U_{t,s}^{\otimes2}\Sym (K_j)_{f_s}\,ds,
\end{equation}
for some $R^\delta$ to be chosen below,
where $(K_j)_f$ is defined like $K_f$ with the kernel~$K$ replaced by $K_j$,
\[(K_j)_{f}(z,z'):=(K_j(x-x')-K_j\ast f(x))\cdot\nabla\log f(z).\]
The defect in the equation for $S$ now reads
\[E^\delta:=\Big(\partial_t+\sum_{i=1}^2(L_{f,i}+A_{f,i})\Big)S^\delta-\Sym(K_f)=(A_{f,1}+A_{f,2})S^\delta+D-R^\delta,\]
with the additional defect $D$ involving the derivative of the cut-off,
\[D_t=\sum_{j\ge1}\int_0^t\chi'_j(t-s)U_{t,s}^{\otimes2}\Sym (K_j)_{f_s}\,ds.\]
Provided that $D\in L^1_tL^2(f^{\otimes2})$, we shall choose $R^\delta$ as in~\eqref{eq:approx-Rdelta} but now approximating the new source $R:=(A_{f,1}+A_{f,2})S+D$. Noting that in these terms the defect $E^\delta$ can be written as in~\eqref{eq:comput-Edelta},
\[E^\delta=(A_{f,1}+A_{f,2})(S^\delta-S)-(R^\delta-R).\]
and arguing as in the high-dimensional case, it thus remains to check
\begin{gather}
D\in L^1(0,\tau_0;L^2(f^{\otimes2})),\label{eq:reg-D}\\
\nabla_{v_1}\tilde P\in L^1(0,\tau_0;L^q(f^{\otimes2})),\label{eq:reg-tilP1}\\
\bar K\cdot\nabla_{f,v_1}\tilde P\,\in L^1(0,\tau_0;L^1(f^{\otimes2})),\label{eq:reg-tilP2}
\end{gather}
with $q:=\tfrac{2r}{2r-1}\vee\frac{r}{2(r-1)}$ such that $K\in L^r(\T^d)$ and $\frac43\le r\le2$. Since by assumption $K\in W^{1,b}(\T^d)$ for some
\[b>b_0:=\tfrac{d}{3d+1-\sqrt{6d^2-d}},\]
we can choose $r$ via $\frac1r=\frac1b-\frac1d$ by Sobolev embedding, and~\eqref{eq:reg-tilP1} then needs to be checked for $q:=\tfrac{2r}{2r-1}$.

We start with the proof of~\eqref{eq:reg-D} for the error term $D$ involving the cut-off derivatives. In terms of the kinetic characteristics, it can be bounded by
\[|D_{t}|\lesssim\langle v\rangle\sum_{j\ge1}2^{\kappa j}\int_{I_j}|K_j(Y_{t-\tau})|d\tau,\]
and thus, by Lemma~\ref{lem:dispers}(ii),
\[\|D_{t}\|_{L^2(f_t^{\otimes2})}\lesssim\sum_{j\ge1}2^{\kappa j/2}\|K_j\|_{L^{2d/(d+1)}(\T^d)}.\]
By Bernstein's inequality on the annulus $|\xi|\simeq2^j$, for $j\ge1$,
\[\|K_j\|_{L^{2d/(d+1)}(\T^d)}\lesssim2^{jd(\frac1{b}-\frac{d+1}{2d})}\|K_j\|_{L^b(\T^d)},\qquad\|K_j\|_{L^b(\T^d)}\lesssim2^{-j}\|\nabla K_j\|_{L^b(\T^d)},\]
hence,
\begin{equation}\label{eq:bnd-D0}
\|D_{t}\|_{L^2(f_t^{\otimes2})}\lesssim\sum_{j\ge1}2^{\frac12j(\kappa+\frac{2d}b-d-3)}\|\nabla K_j\|_{L^b(\T^d)}.
\end{equation}
Choosing $\kappa:=d+3-\frac{2d}{b_0}\in(0,1)$, the dyadic factor is $2^{-\e j}$ with $\e:=d(\frac1{b_0}-\frac1b)>0$ since $b>b_0$. Summing and using $\|\nabla K_j\|_{L^b(\T^d)}\le\|\nabla K\|_{L^b(\T^d)}$ proves~\eqref{eq:reg-D}.

We turn to~\eqref{eq:reg-tilP1}. Repeating~\eqref{eq:dec-nabP}, but now noting that on the support of $\chi_j(t-s)$ the factor $t-s$ is bounded by $2^{-\kappa j}$, we get
\begin{equation*}
|\nabla_{v_1}\tilde P_t|\lesssim\langle v\rangle\sum_{j\ge0}\int_0^t\chi_j(t-s)\Big(|K_j(Y_s)|+2^{-\kappa j}|\nabla K_j(Y_s)|\Big)ds,
\end{equation*}
and thus, by Lemma~\ref{lem:dispers}(ii),
\begin{equation*}
\|\nabla_{v_1}\tilde P_t\|_{L^q(f_t^{\otimes2})}\lesssim\|K\|_{L^1(\T^d)}+\sum_{j\ge1}2^{-\kappa j/q}\Big(\|K_j\|_{L^{\frac{dq}{d+q-1}}(\T^d)}+2^{-\kappa j}\|\nabla K_j\|_{L^{\frac{dq}{d+q-1}}(\T^d)}\Big),
\end{equation*}
where the first term accounts for $K_0$. By Bernstein's inequality, the term involving $\nabla K_j$ is larger than the other one since $\kappa<1$, and its norm can be bounded by the weaker norm $\|\nabla K_j\|_{L^b(\T^d)}\lesssim\|\nabla K\|_{L^b(\T^d)}$ up to a suitable dyadic factor: we obtain
\begin{equation}\label{eq:bnd-nabP0}
\|\nabla_{v_1}\tilde P_t\|_{L^q(f_t^{\otimes2})}\lesssim1+\sum_{j\ge1}2^{j(\frac db-\kappa(1+\frac1q)-\frac{d+q-1}{q})}\|\nabla K_j\|_{L^b(\T^d)}.
\end{equation}
By the choice of $b_0$, $q$, and $\kappa$, the dyadic factor is equal to $2^{-\e'j}$ with $\e'=(2d+1-\frac{d}{b_0})(\frac1{b_0}-\frac1b)>0$, which then proves~\eqref{eq:reg-tilP1}. Note that the choice of $b>b_0$ is precisely motivated to ensure the existence of some $\kappa>0$ such that both dyadic exponents in~\eqref{eq:bnd-D0} and~\eqref{eq:bnd-nabP0} are strictly negative; they vanish at $b=b_0$.

We finally turn to~\eqref{eq:reg-tilP2}. Similarly as in~\eqref{eq:decomp-prodKP}, now recalling again that $\chi_j$ is supported on $[0,2^{-\kappa j}]$, we can bound
\begin{equation*}
|\bar K\cdot\nabla_{f,v_1}\tilde P_t|\lesssim \langle v\rangle^2\sum_{j\ge0}\big(|K(x_1-x_2)|+1\big)\int_0^{t\wedge 2^{-\kappa j}}\big(|K_j(Y_{t-\tau})|+\tau|\nabla K_j(Y_{t-\tau})|\big)\,d\tau,
\end{equation*}
and thus, by Lemma~\ref{lem:dispers}(i) and H\"older's inequality,
\begin{multline}\label{eq:bnd-prod-v0}
\|\bar K\cdot\nabla_{f,v_1}\tilde P_t\|_{L^1(f_t^{\otimes2})}\lesssim \sum_{j\ge0}\int_0^{t\wedge 2^{-\kappa j}}\Big(\|\mathfrak G_{C\tau}\ast|K|\|_{L^{r'}(\T^d)}\|K_j\|_{L^r(\T^d)}\\[-3mm]
+\tau\|\mathfrak G_{C\tau}\ast|K|\|_{L^{b'}(\T^d)}\|\nabla K_j\|_{L^b(\T^d)}\Big)\,d\tau.
\end{multline}
Since by assumption we have $K\in L^r(\T^d)$ and $\nabla K\in L^b(\T^d)$, and since Young's convolution inequality with $d+2-2d/b\ge\kappa-1$ yields
\[\|\mathfrak G_{C\tau}\ast g\|_{L^{r'}(\T^d)}+\tau\|\mathfrak G_{C\tau}\ast g\|_{L^{b'}(\T^d)}\lesssim \tau^{\kappa-1}\|g\|_{L^{r}(\T^d)},\]
we are led to
\begin{equation*}
\|\bar K\cdot\nabla_{f,v_1}P_t\|_{L^1(f_t^{\otimes2})}\lesssim\sum_{j\ge0}\int_0^{t\wedge 2^{-\kappa j}}\tau^{\kappa-1}d\tau\lesssim1.
\end{equation*}
This proves~\eqref{eq:reg-tilP2}, and the conclusion follows.\qed

\subsubsection{Case $d=2$}
We use the same construction as in the case $3\le d\le5$, now with $\kappa=\sqrt2-1$.
As $K\in W^{a,1}(\T^2)$ for some $1/{\sqrt2}<a<1$, we have $K\in L^r(\T^2)$ with $r=2/(2-a)$ by the Sobolev embedding. Noting that $q=\frac{2r}{2r-1}\vee\frac{r}{2(r-1)}<\frac32$, it remains to check~\eqref{eq:reg-D}--\eqref{eq:reg-tilP2} with $q=3/2$. To this aim, we shall repeat the same estimates as above, now using Bernstein's inequality in the following form, for any $1\le p\le\infty$,
\[\|K_j\|_{L^p(\T^d)}+2^{-j}\|\nabla K_j\|_{L^p(\T^d)}\lesssim 2^{j(2(1-\frac1p)-a)}\|K\|_{W^{a,1}}.\]
First, for~\eqref{eq:reg-D}, the bound~\eqref{eq:bnd-D0} becomes
\[\|D_t\|_{L^2(f_t^{\otimes2})}\lesssim\sum_{j\ge1}2^{\kappa j/2}\|K_j\|_{L^{4/3}(\T^2)}\lesssim\sum_{j\ge1}2^{j(\frac{1+\kappa}2-a)},\]
which is bounded as the choice of $\kappa$ yields $(1+\kappa)/2=1/\sqrt2<a$.
Next, for~\eqref{eq:reg-tilP1}, the bound~\eqref{eq:bnd-nabP0} becomes
\begin{equation*}
\|\nabla_{v_1}\tilde P_t\|_{L^{3/2}(f_t^{\otimes2})}\lesssim1+\sum_{j\ge1}2^{-2\kappa j/3}\Big(\|K_j\|_{L^{6/5}(\T^2)}+2^{-\kappa j}\|\nabla K_j\|_{L^{6/5}(\T^2)}\Big)\lesssim1+\sum_{j\ge1}2^{j((4-5\kappa)/3-a)},
\end{equation*}
which is bounded as the choice of $\kappa$ yields $(4-5\kappa)/3<(1+\kappa)/2<a$. Finally, for~\eqref{eq:reg-tilP2}, we start from~\eqref{eq:bnd-prod-v0} with $b=1$ and use Young's convolution inequality in the forms
\[\|\mathfrak G_{C\tau}\ast g\|_{L^{r'}(\T^2)}\lesssim\tau^{2a-2}\|g\|_{L^r(\T^2)},\qquad\|\mathfrak G_{C\tau}\ast g\|_{L^\infty(\T^2)}\lesssim\tau^{a-2}\|g\|_{L^r(\T^2)},\]
together with Bernstein's inequality, to the effect of
\[\|\bar K\cdot\nabla_{f,v_1}\tilde P_t\|_{L^1(f_t^{\otimes2})}\lesssim\sum_{j\ge0}\int_0^{t\wedge2^{-\kappa j}}\big(\tau^{2a-2}+2^{(1-a)j}\tau^{a-1}\big)\,d\tau\lesssim\sum_{j\ge0}\big(2^{-\kappa(2a-1)j}+2^{j(1-a(1+\kappa))}\big)\,d\tau,\]
which is bounded as the choice of $a$ and $\kappa$ precisely ensures that the last dyadic exponent is $1-a(1+\kappa)=1-a\sqrt2<0$. This concludes the proof.\qed

\section{Mean field, fluctuations, and other consequences}
This final section is devoted to the proof of Corollaries~\ref{cor:mf-fluct} and~\ref{cor:finer} from the convergence of the likelihood ratios, Theorem~\ref{th:main}. In the sequel, let $t\in[0,t_0]$ be fixed, and drop it from the notation. 

Since $H_N\ge0$ and $\int_{\Dd^N}H_Nf^{\otimes N}=1=\E[H]$, note that convergence in law in Theorem~\ref{th:main} implies the uniform integrability of $H_N$ under $f^{\otimes N}$. In addition, from this uniform integrability and from the joint convergence $(W_N,H_N)\Rightarrow(W,H)$ under $f^{\otimes N}$, we can deduce for any bounded continuous cylindrical functional $g$,
\begin{equation}\label{eq:jointconvHW-mom}
\|H_N-g(W_N)\|_{L^1(f^{\otimes N})}\to\E[|H-g(W)|].
\end{equation}
By density, for any $\e>0$, we can thus find a bounded smooth cylindrical functional $g_\e$ such that
\begin{equation}\label{eq:approx-Hgeps}
\E[|H-g_\e(W)|]\le\e,\qquad\limsup_{N\uparrow\infty} \|H_N-g_\e(W_N)\|_{L^1(f^{\otimes N})}\le\e.
\end{equation}

\subsection{Mean-field limits: proof of Corollary~\ref{cor:mf-fluct}(i)}
We start with the proof of the mean-field limit. Given $k\ge1$ and~$h_k\in C_b(\Dd^k)$, we can write
\begin{equation}\label{eq:rewr-FNk-fk}
\int_{\Dd^k}h_k(F_{N,k}-f^{\otimes k})=\int_{\Dd^N}J_{N,k}(h_k)F_N=\int_{\Dd^N}J_{N,k}(h_k)H_Nf^{\otimes N},
\end{equation}
with
\[J_{N,k}(h_k):=\binom{N}{k}^{-1}\sum_{\sigma\subset[N]:\sharp\sigma=k}\Big(h_k(z_\sigma)-\int_{\Dd^k}h_kf^{\otimes k}\Big).\]
Note that $J_{N,k}(h_k)$ is uniformly bounded and that it tends to~$0$ in $L^2(f^{\otimes N})$, hence in $f^{\otimes N}$-probability. By the uniform integrability of $H_N$ under $f^{\otimes N}$, which follows from Theorem~\ref{th:main}, we deduce that~\eqref{eq:rewr-FNk-fk} tends to $0$. This proves the propagation of chaos: $F_{N,k}\to f^{\otimes k}$ narrowly on $\Dd^k$.

Next, we show that this convergence can be upgraded to hold in total variation.
Given $k\ge1$ and~$B\subset\Dd^k$, let $m_N=\lfloor N/k\rfloor$ and consider
\[X_B(z_{[N]}):=\frac1{m_N}\sum_{j=1}^{m_N}\mathds1_B(z_{(j-1)k+1},\ldots,z_{jk}).\]
By exchangeability of $F_N$, for any $\e>0$, we can bound
\[|F_{N,k}(B)-f^{\otimes k}(B)|\le\int_{\Dd^N}|X_B-f^{\otimes k}(B)|\, F_N\le\e+F_N(\{|X_B-f^{\otimes k}(B)|>\e\}).\]
Using the likelihood ratio $H_N$ to change measures in the last term, we get for any $\delta>0$,
\begin{equation}\label{eq:change-meas}
|F_{N,k}(B)-f^{\otimes k}(B)|
\le\e+F_N(\{\log H_N>\delta N\})+e^{\delta N}f^{\otimes N}(\{|X_B-f^{\otimes k}(B)|>\e\}).
\end{equation}
Standard concentration under the product law gives that the last term is bounded by $e^{\delta N}e^{-cm_N\e^2}$. As~$m_N$ grows linearly in $N$, we can choose $\delta$ small enough so that it tends to $0$ as $N\uparrow\infty$. On the other hand, by the uniform integrability of $H_N$ under $f^{\otimes N}$, which follows from Theorem~\ref{th:main}, we find
\[F_N(\{\log H_N>\delta N\})=\int_{\Dd^N}H_N\mathds1_{\log H_N>\delta N}f^{\otimes N}\to0.\]
Hence, the limsup of~\eqref{eq:change-meas} is $\le\e$. As $\e$ is arbitrary, this concludes $F_{N,k}\to f^{\otimes k}$ in total variation.

Finally, we check that the same conclusion holds if $k=k(N)$ is not fixed but $k(N)=o(N)$. In that case, note that $m_N=\lfloor N/k(N)\rfloor\to\infty$. Repeating~\eqref{eq:change-meas} and the concentration estimate under $f^{\otimes N}$, but now choosing $\delta_N:=\eta m_N/N$ for some $\eta>0$, we find
\begin{equation*}
|F_{N,k(N)}(B)-f^{\otimes k(N)}(B)|
\le\e+F_N(\{\log H_N>\eta m_N\})+e^{(\eta-c\e^2)m_N}.
\end{equation*}
Choosing $\eta<c\e^2$ and using $m_N\to\infty$, the limsup of the right-hand side is again $\le\e$, which concludes the proof of Corollary~\ref{cor:mf-fluct}(i).\qed

\subsection{Fluctuations: proof of Corollary~\ref{cor:mf-fluct}(ii)}
Given $h\in C^\infty_c(\Dd)$, consider the characteristic functional of the empirical fluctuation field~$W_N$ under $F_N$,
\[\int_{\Dd^N}e^{iW_N(h)}F_N=\int_{\Dd^N}e^{iW_N(h)}H_Nf^{\otimes N}.\]
By Theorem~\ref{th:main}, we have $(e^{iW_N(h)},H_N)\Rightarrow(e^{iW(h)},H)$ under $f^{\otimes N}$. By the uniform integrability of~$H_N$ and the boundedness of the complex exponential, we deduce
\[\int_{\Dd^N}e^{iW_N(h)}F_N\to\E[e^{iW(h)}H].\]
By L\'evy's theorem, this proves $W_N\Rightarrow \zeta$ in $\Dc'(\Dd)$ under $F_N$, where the law of $\zeta$ is absolutely continuous with respect to the law of $W$, with Radon-Nikodym derivative given by $H$. As shown in~\cite[Section~7.3]{DuJa-26}, this limit $\zeta$ is equivalently described as the unique mild solution of~\eqref{eq:fluct-Vlas}.

To conclude, it remains to check tightness of $W_N$ in $H^{-s}(\Dd)$ for $s>d$.
The choice $s>d$ ensures $\sup_z\|\delta_z\|_{H^{-s}(\Dd)}<\infty$, and the standard Hilbert-valued central limit theorem therefore yields $W_N\Rightarrow W$ in $H^{-s}(\Dd)$ under the product law $f^{\otimes N}$. In particular, this proves the tightness of $W_N$ in $H^{-s}(\Dd)$ under~$f^{\otimes N}$.
Since Theorem~\ref{th:main} ensures that the likelihood ratio $H_N$ is uniformly integrable under~$f^{\otimes N}$, tightness under $F_N$ follows as well.\qed

\subsection{Total variation distance to chaos: proof of Corollary~\ref{cor:finer}(i)}
We focus on~\eqref{eq:conv-dTV-FNk}, while~\eqref{eq:conv-dTV} actually follows already from~\eqref{eq:jointconvHW-mom} with $g\equiv1$. Let $k=k(N)$ be a sequence with $1\le k\le N$ and $k/N\to\theta$. We start by writing
\[d_\TV(F_{N,k},f^{\otimes k})=\tfrac12\E_{f^{\otimes k}}[|H_{N,k}-1|],\]
in terms of the $k$-particle likelihood ratio $H_{N,k}:=F_{N,k}/f^{\otimes k}$. The latter can be represented alternatively as a conditional expectation
\[H_{N,k}=\E_{f^{\otimes N}}[H_N\|z_1,\ldots,z_k].\]
Given $\e>0$, we now use Theorem~\ref{th:main} in form of~\eqref{eq:approx-Hgeps}: replacing $H_N$ by some bounded smooth cylinder~$g_\e(W_N)$, the above yields
\[d_\TV(F_{N,k},f^{\otimes k})=\tfrac12\E_{f^{\otimes N}}\Big[\Big|\E_{f^{\otimes N}}[g_\e(W_N)\|z_1,\ldots,z_k]-1\Big|\Big]+O(\e).\]
Decomposing
\[W_N=U_{N,k}+U_{N,k}',\qquad U_{N,k}=N^{-\frac12}\sum_{i=1}^k(\delta_{z_i}-f),\qquad U_{N,k}'=N^{-\frac12}\sum_{i=k+1}^N(\delta_{z_i}-f),\]
note that $U_{N,k}$ and $U_{N,k}'$ are independent and that $(U_{N,k},U_{N,k}')\Rightarrow(\sqrt\theta W,\sqrt{1-\theta}W')$ under $f^{\otimes N}$, where $W'$ is an independent copy of $W$. The above then yields
\begin{eqnarray*}
d_\TV(F_{N,k},f^{\otimes k})
&=&\tfrac12\E_{f^{\otimes N}}\Big[\Big|\E_{f^{\otimes N}}\big[g_\e(U_{N,k}+U_{N,k}')\big\|U_{N,k}\big]-1\Big|\Big]+O(\e)\\
&\to&\tfrac12\E\Big[\big|\E[g_\e(Z_\theta)\|W]-1\big|\Big]+O(\e).
\end{eqnarray*}
with the shorthand notation $Z_\theta:=\sqrt\theta W+\sqrt{1-\theta}W'$.
By~\eqref{eq:approx-Hgeps}, using that $Z_\theta$ has the same law as~$W$, we conclude, by the arbitrariness of $\e$,
\[d_\TV(F_{N,k},f^{\otimes k})\to\tfrac12\E\Big[\big|\E[H(Z_\theta)\|W]-1\big|\Big].\]
It remains to recognize the limit and show that $\E[H(Z_\theta)\|W]$ is the Radon-Nikodym derivative of the law of $\sqrt\theta\zeta+\sqrt{1-\theta}W'$ with respect to that of $W$. To this aim, it suffices to note that, for any bounded cylindrical functional~$\Phi$,
\[\E[\Phi(W)H(Z_\theta)]=\E[\Phi(Z_\theta)H(W)]=\E[\Phi(\sqrt\theta W+\sqrt{1-\theta}W')H(W)]=\E[\Phi(\sqrt\theta \zeta+\sqrt{1-\theta}W')],\]
where the first equality follows from exchangeability of $(W,Z_\theta)$ and where the last equality follows from the fact that $H(W)$ is the Radon-Nikodym derivative of the law of $\zeta$ with respect to that of $W$.\qed

\subsection{Microscopic statistics: proof of Corollary~\ref{cor:finer}(ii)}
Consider the marked point process of rescaled close pairs,
\[\Pc_N:=\sum_{1\le i<j\le N}\delta_{\xi_{ij}},\qquad \xi_{ij}:=(x_i,v_i,v_j,N^{2/d}(x_i-x_j))\in\T^d\times(\R^d)^3,\]
where relative positions $x_i-x_j\in\T^d$ are implicitly represented in $[-1/2,1/2)^d$. We shall study the convergence in law of this process, viewed as an element of the space of locally finite point measures on $\T^d\times(\R^d)^3$, endowed with the vague topology.

By Theorem~\ref{th:main} in the form~\eqref{eq:approx-Hgeps}, it actually suffices to show that the convergence results of Corollary~\ref{cor:finer}(ii) hold under the product law $f^{\otimes N}$, with $\zeta$ replaced by $W$ in the limit. More precisely, it suffices to show the following, for all $r\ge0$:
\begin{enumerate}[(a)]
\item $(\Pc_N,W_N)\Rightarrow(\Pc,W)$ under $f^{\otimes N}$, where $\Pc$ is a Poisson process, independent of $W$, with intensity
\[d\nu(x,v,v',y):=\tfrac12f(x,v)f(x,v')dxdvdv'dy;\]
\item $\E_{f^{\otimes N}}[\Phi(W_N)\mathds1_{N^{2/d}D_N>r}]\to \E[\Phi(W)]\,e^{-\frac12|B|r^d\int|\rho|^2}$, for any bounded smooth cylindrical functional~$\Phi$ and where $D_N$ is the minimal interparticle distance;
\smallskip\item $\frac1N\sum_{i=1}^N\mathds1_{N^{1/d}D_{N,i}>r}\to\int_{\T^d}\rho e^{-|B|r^d\rho}$ in $f^{\otimes N}$-probability, where $D_{N,i}$ is the distance from particle~$i$ to its nearest neighbor.
\end{enumerate}
Under the product law $f^{\otimes N}$, these properties are classical and related to Poisson approximation for U-statistics. Item~(a) is essentially contained in~\cite[Theorem~3.1]{DST-16}, and item~(c) in~\cite{Penrose-03,PeYu-03}. We include short proofs for completeness.

\medskip\noindent
{\bf Step~1:} Proof of~(a).\\
We aim to show, for any bounded smooth cylindrical functional $\Phi$ and any $0\le h\in C_c(\T^d\times(\R^d)^3)$,
\[\E_{f^{\otimes N}}\Big[\Phi(W_N)e^{-\Pc_N(h)}\Big]\to\E[\Phi(W)]\exp\Big(-\int_{\T^d\times(\R^d)^3}(1-e^{-h})\,d\nu\Big),\]
where the second limit factor is indeed the characteristic functional of $\Pc$.
Equivalently, setting~$e^{-h}=1-g$, we shall show for any $g\in C_c(\T^d\times(\R^d)^3)$ with $0\le g\le1$,
\begin{equation}\label{eq:conv-PN-todo}
\E_{f^{\otimes N}}\bigg[\Phi(W_N)\prod_{1\le i<j\le N}(1-g(\xi_{ij}))\bigg]\to\E[\Phi(W)]\exp\Big(-\int_{\T^d\times(\R^d)^3}g\,d\nu\Big).
\end{equation}
To this aim, first note that changing variables yields, for $p_N:=\E_{f^{\otimes N}}[g(\xi_{12})]$,
\begin{multline}\label{eq:lim-pN}
N^2p_N=N^2\int_{\Dd^2}g(x,v,v',N^{2/d}(x-x'))\,f(x,v)\,f(x',v')\,dxdvdx'dv'\\
=\int_{\T^d\times(\R^d)^2\times N^{2/d}[-\frac12,\frac12)^d}g(x,v,v',y)\,f(x,v)\,f(x-N^{-2/d}y,v')\,dxdvdv'dy\to2\int_{\T^d\times(\R^d)^3}g\,d\nu.
\end{multline}
Let us then compare $\prod_{1\le i<j\le N}(1-g(\xi_{ij}))$ to $\prod_{1\le i<j\le N}(1-p_N)$ and expand the difference into a telescoping sum, progressively replacing each~$g(\xi_{ij})$ by its expectation $p_N$. Noting that for distinct pairs $\{i,j\}\ne\{k,l\}$ we have
\[\E_{f^{\otimes N}}[g(\xi_{ij})g(\xi_{kl})]\lesssim N^{-4},\]
we can easily deduce
\[\E_{f^{\otimes N}}\Big[\Phi(W_N)\prod_{1\le i<j\le N}(1-g(\xi_{ij}))\Big]=\E_{f^{\otimes N}}[\Phi(W_N)](1-p_N)^{\binom N2}+O(N^{-1/2}),\]
and the claim~\eqref{eq:conv-PN-todo} then follows from~\eqref{eq:lim-pN}.

\medskip\noindent
{\bf Step~2:} Proof of~(b).\\
This second result readily follows from~\eqref{eq:conv-PN-todo} applied to $g(x,v,v',y)=\mathds1_{|y|\le r}$, noting that for this choice of $g$ we have $\prod_{i<j}(1-g(\xi_{ij}))=\mathds1_{N^{2/d}D_N>r}$.

\medskip\noindent
{\bf Step~3:} Proof of~(c).\\
Given $r\ge0$, consider the random variables
\[Z_N:=\frac1N\sum_{i=1}^NY_i,\qquad Y_i=\mathds1_{N^{1/d}D_{N,i}>r}.\]
On the one hand, by exchangeability and the definition of $D_{N,1}$, with $r_N:=N^{-1/d}r$,
\[\E_{f^{\otimes N}}[Z_N]=\E_{f^{\otimes N}}[Y_1]=f^{\otimes N}(\{D_{N,1}>r_N\})=\int_{\T^d}\rho(x)\,\Big(1-\int_{B_{r_N}(x)}\rho\Big)^{N-1}\,dx\to \int_{\T^d}\rho e^{-|B|r^d\rho}.\]
On the other hand, we similarly compute the conditional expectation of a product,
\begin{multline*}
\E_{f^{\otimes N}}[Y_1Y_2\|x_1,x_2]=f^{\otimes N}(D_{N,1},D_{N,2}>r_N\|x_1,x_2)\\
=\mathds1_{|x_1-x_2|>r_N}\Big(1-\int_{B_{r_N}(x_1)\cup B_{r_N}(x_2)}\rho\Big)^{N-2}\to e^{-|B|r^d(\rho(x_1)+\rho(x_2))}\quad\text{for a.e. $x_1,x_2$},
\end{multline*}
and therefore
\[\E_{f^{\otimes N}}[|Z_N|^2]=\frac1N\E_{f^{\otimes N}}[Y_1]+\frac{N-1}{N}\E_{f^{\otimes N}}[Y_1Y_2]\to\Big(\int_{\T^d}\rho e^{-|B|r^d\rho}\Big)^2.\]
As this is the square of the limit of $\E_{f^{\otimes N}}[Z_N]$, we conclude $Z_N\to\int_{\T^d}\rho e^{-|B|r^d\rho}$ in $L^2(f^{\otimes N})$.\qed

\bigskip
\subsection*{Acknowledgements}
MD acknowledges financial support from the European Union (ERC, PASTIS, Grant Agreement n$^\circ$101075879).\footnote{{Views and opinions expressed are however those of the authors only and do not necessarily reflect those of the European Union or the European Research Council Executive Agency. Neither the European Union nor the granting authority can be held responsible for them.}} PEJ was partially supported by NSF DMS Grant 2508570.

\bigskip
\bibliographystyle{plain}
\bibliography{biblio2}
\end{document}